\documentclass[11pt,a4paper,final]{amsart}
\usepackage{tempstyle}

\usepackage{todonotes}

\newcommand{\CohlPTwo}{{\cat{Coh}^{\mathrm{ff}}_{L}({\P^2})}}

\newcommand{\tor}{\operatorname{tor}}
\newcommand{\tf}{\operatorname{tf}}

\newcommand{\supp}{\operatorname{Supp}}

\newcommand{\Tot}{\operatorname{Tot}}
\newcommand{\Pimodinf}{\Pi\cat{-mod}_\infty}
\newcommand{\Pimodtor}{\Pi\cat{-mod}_u}
\newcommand{\Pimod}{\Pi\cat{-mod}}
\newcommand{\sH}{\mathcal H}

\usepackage{graphicx}
\newcommand{\newtilt}[1]{\rotatebox[origin=c]{-30}{$#1$}}
\newcommand{\newbacktilt}[1]{\rotatebox[origin=c]{30}{$#1$}}

\newcommand{\tilt}[1]{\underset{\rightarrow}{\mathsf{tilt}}(#1)}
\newcommand{\backtilt}[1]{\underset{\leftarrow}{\mathsf{tilt}}(#1)}
\RequirePackage[backend = biber, style = numeric, ibidtracker=true, maxbibnames=4]{biblatex}
\title{The ADHM construction as an equivalence of derived categories}
\author{Søren Gammelgaard}
\address{Università degli Studi di Milano, Dipartimento di Matematica, Via Cesare Saldini 50, 20133 Milano, Italy}
\email{soren.gammelgaard@unimi.it}

\begin{document}

		\begin{abstract}
		We define the category of freely framable sheaves on $\P^2$, and show that this category is derived equivalent to the category of modules of the ADHM quiver algebra. We also show that this derived equivalence is realised through Happel-Reiten-Smalø tilting with respect to explicit torsion theories in either category.
		
	\end{abstract}
		\maketitle

	\section{Introduction}
	
	Moduli spaces of framed torsion-free sheaves on $\P^2$ are well-studied objects. In particular, what's known as the `ADHM construction', originally from \cite{ADHM}, shows that these moduli spaces can be constructed as moduli spaces of representations of a certain quiver algebra.  
	
	Nakajima\cite{Nakajimabook} showed that the ADHM construction in fact provides moduli spaces of framed torsion-free sheaves with the structure of a \emph{Nakajima quiver variety}\cite{Nakajima98}. Such varieties are irreducible and when smooth (as the moduli spaces of framed torsion-free sheaves are) they are quasiprojective hyperk\"ahler varieties \cite{BelSche}.
	
	More precisely, Nakajima showed (building on Barth \cite{Barth77}) that for any pair of positive integers $r, n$, the moduli space of torsion-free framed sheaves $(\shf F, \alpha_{\shf F})$ of rank $r$ such that $\dim H^1(\P^2, \shf F(-1)) = n$ on $\P^2$ is isomorphic to the moduli space of \emph{stable} modules of dimension $(r,n)$ of the \textit{ADHM} quiver algebra $\Pi$.
	
	The goal of this paper is to show that the correspondence between framed torsion-free sheaves on $\P^2$ and stable $\Pi$-modules can be thought of as one half of a derived equivalence of categories. Indeed, letting $L = \{z=0\}\subset \P^2$, given a torsion-free framed sheaf $(\shf F, \alpha_{\shf F})$ on $\P^2$, we have by definition that $\alpha_{\shf F}\colon \shf F|_L\isoto \OO_{L}^{\oplus r}$ is an isomorphism (for some $r$), and one can also show that $\shf F$ is \emph{locally} free in some neighbourhood of $L$. 
	We can then define a category $\CohlPTwo$ of coherent $\OO_{\P^2}$-modules $\shf F$ that are both free along $L$ and locally free in a neighbourhood of $L$. We shall call objects in this category \emph{freely framable sheaves}. This category is the target of our derived equivalence. More explicitly, we prove:
	
	\begin{theorem}\label{thm:mainIntro}
		The category $\CohlPTwo$ of freely framable sheaves is abelian.

		There is an equivalence of derived categories \[\phi\colon D^b(\CohlPTwo)\isoto D^b(\Pimod).\]
	\end{theorem}
	
		In order to prove \cref{thm:mainIntro}, we shall adapt the proof techniques used by Nakajima in \cite{Nakajimabook} to work with objects in the derived categories. The use of the category $\CohlPTwo$ introduces a theoretical obstacle: we shall have to show that there is an equivalence of $D^b(\CohlPTwo)$ with the triangulated category $D^b_{\CohlPTwo}(\Coh{\P^2})$, the latter denoting the subcategory of $D^b(\Coh{\P^2})$ consisting of the objects all of whose cohomology objects lie in $\CohlPTwo$. We  prove this fact in \cref{prop:EquivOfDerivedCats}.
		
		We shall also exhibit \emph{torsion theories} in both $D^b(\CohlPTwo)$ and in $D^b(\Pimod)$, and show that the equivalence $\phi$ restricts to a Happel-Reiten-Smalø-tilting \cite{HappelReitenSmalø} (i.e., \emph{HRS-tilting})  at the torsion theories, proving:
		\begin{theorem}\label{thm:mainIntro2}
				There is a natural torsion theory $ \mathfrak{T} = (\CohlPTwo^{T}, \CohlPTwo^{tf})$ of the category $\CohlPTwo$, and the category $\Pimod$ has a torsion theory $\mathfrak S = (\Pimodinf, \Pimodtor)$. Let $\tilt{\CohlPTwo, \mathfrak{T}}$ be the forward HRS-tilt of $\CohlPTwo$ with respect to $\mathfrak T$. The equivalence $\phi$ induces an isomorphism of abelian categories $\tilt{\CohlPTwo, \mathfrak{T}}\isoto \Pimod$, and an equivalence of tilting theories $(\CohlPTwo)^{tf}, \CohlPTwo^T[-1]) \cong \mathfrak S$.
		\end{theorem}
		 We will find that $\CohlPTwo^{tf}$ is the subcategory of torsion-free sheaves on $\P^2$, and $\Pimodinf$ the category of stable $\Pi$-modules, thereby showing that \cref{thm:mainIntro2} indeed generalises Nakajima's result \cite[Theorem 2.1]{Nakajimabook}. An interesting corollary of our results is that the HRS-tilt cannot induced by a tilting object in $\CohlPTwo$.
		
		Finally, we mention a connection to the work \cite{HenniMarcosVidalMartins} of Henni, Marcos, and Vidal Martins.  They proved that there exists a functor from the category of finite-dimensional $\Pi$-modules to a particular category of \emph{perverse} sheaves on $\P^2$, we show in \cref{thm:HMVM} that their functor is in fact an equivalence.

	\subsection{Organisation of the paper}
		In \cref{sec:Homalg}, we collect certain homological prerequisites. We are quite certain that most of these are known by experts, but we're unaware of a good source -- and in any case, the proofs are elegant enough to be worth repeating.
		In particular, we collect the necessary material on torsion theories and tilting, following \cite{HappelReitenSmalø}.
		
		Following that, in \cref{sec:FramableSheaves}, we introduce the category of \emph{framable} sheaves on $\P^2$ and investigate its properties. In \cref{sec:ADHMModules} we do the same for the category of modules of the ADHM quiver algebra, and in \cref{sec:theFunctors} we construct the triangulated functors that we need for the equivalence and prove \cref{thm:mainIntro} as \cref{thm:main}.  \Cref{sec:tilting} is concerned with proving \cref{thm:mainIntro2} and a corollary.
		
		In \cref{sec:pervy}, we show that \cref{thm:mainIntro2} lets us slightly improve a special case of a theorem from \cite{HenniMarcosVidalMartins}.
	
	\subsubsection*{Acknowledgments}
	I thank Emanuele Pavia, Felix K\"ung, Julie Symons, Lukas Bertsch, and Amnon Neeman for useful conversations, together with Balázs Szendr\H{o}i, who also told me about \cref{lem:leftDerivedRestrictions}. The correct definition of the category $\CohlPTwo$ and the hunch that \cref{prop:EquivOfDerivedCats} might be true appeared to me one morning while visiting Isha Dwesar and Conrad Leaton Gray, whom I thank for their friendship and hospitality. I was, at various times, supported by a SISSA Mathematical Fellowship, and by MUR – Dipartimento di Eccellenza 2023–2027, codice CUP G43C22004580005 – codice progetto DECC23\_012\_DIP. 
	
	\subsubsection*{Statement on AI use}
	For this paper, I have used AI only for finding references. All mathematical content and all writing was done entirely by me.

	\subsubsection{Notation}
		Given an algebra $A$, we use the term $A$-\emph{module} always to mean \emph{left} $A$-module. Given an abelian category $\cat A$, we write $K^b(\cat A)$ for the category of bounded complexes of objects in $\cat A$, and $D^b(\cat A)$ for the derived bounded category of $\cat A$.
		
	If $\cat A$ is an abelian category, we write an object in $K^b(\cat A)$ as \[M^\bullet = (\cdots \to M^{i-1}\overset{d_{i-1}}{\to}M^i\overset{d_{i-1}}{\to}M^{i+1}\to \cdots).\]
	We shall usually not distinguish notation-wise an element in $K^b(\cat A)$ from its image in $D^b(\cat A) $, trusting that it will be clear from context. We shall always consider $\cat A$ as a subcategory of $D^b(\cat A)$, namely as the heart of the standard $t$-structure on $D^b(\cat A)$ 
	
	Given an object $x\in D^b(\cat A)$, let $m, n$ be the smallest, respectively largest, integer $k$ such that $H^k(x)\ne 0$.  We then term the interval $[m,n]\subset \Z$ the \emph{cohomological amplitude} of $x$, and the difference $n-m$ the \emph{amplitude length} of $x$.
	
	As standard, if $\cat B$ is an abelian category and $\cat A\subset \cat B$ is an abelian subcategory, we let $D^b_{\cat A}(\cat B)$ denote the triangulated category of objects in $D^b(\cat B)$ all of whose cohomology objects lie in $\cat A$.

	Given a left exact functor between abelian categories $F\colon \cat A\to \cat B$, we shall use $\R F\colon D^b(\cat A)\to D^b(\cat B)$ for its induced functor on the derived categories, and $\R^iF$ for the $i$th right derived functor of $F$. Similarly, given a right exact functor $G\colon \cat A\to \cat B$, we denote its $i$th left derived functor by $\mathbb L^i G$, and the induced functor on the triangulated categories will be $\mathbb L G$.
	
	We shall often have to consider the cohomology objects of complexes of sheaves, and sometimes the sheaf cohomology groups of these cohomology objects. In order to reduce confusion, given a complex $\shf F^\bullet$ of coherent sheaves, we therefore always denote its $k$th cohomology object by $\sH^k(\shf F^\bullet)$.
	
	Any double complex appearing will be written as having morphisms going \emph{rightwards} and \emph{downwards}. When taking the cohomology of a double complex $C^{\bullet, \bullet} = (C^{p,q}, d_\rightarrow, d_\downarrow)_{p,q\in \Z}$, we shall write $ H^p_\rightarrow(C^{\bullet, \bullet} ) $ for the $p$th cohomology taken in the rightwards direction, and $ H^q_\downarrow(C^{\bullet, \bullet} ) $ for the $q$th cohomology taken in the downwards direction, both these cohomology objects are then complexes.
	
	Finally, given an vector space or sheaf $X$, we use $X\dual$ to denote its dual.

\section{Some homological algebra}\label{sec:Homalg}
	
	In this section, we state some preliminary results on homological algebra, and we collect the material on tilting of derived categories that we will need later. 
	
	\subsection{Ext functors and abelian subcategories}
	We shall in this paper consider abelian categories $A$ that have neither enough injectives nor enough projectives. For such an $A$, it is possible to define the $\Ext^n_A(-,-)$-bifunctors as $\Ext^n_A(X,Y) \coloneqq \Hom_{D^b(A)}(X, Y[n])$, equivalently through Yoneda's definition as equivalence classes of length $n$-extensions, see\eg \cite[Tag 06XP]{Stacks}. In fact, it is this latter definition that we use in order to prove the first auxiliary lemmata.
	
		\begin{lemma}\label{lem:InjectiveExts}
		Suppose that $A$ is an abelian subcategory of the abelian category $B$, and let $\iota\colon A\to B$ be the inclusion functor. Suppose also that for some $n>0$, we have $\Ext^n_A(-,-) \cong \Ext^n_B(\iota(-), \iota(-))$. Then the natural transformation 
		\[E\colon \Ext^{n+1}_A(-,-) \to \Ext^{n+1}_B(\iota(-), \iota(-)) \] is injective, in the sense that for any objects $x,y$ of $A$, the induced morphism
		\[E_{x,y}\colon \Ext^{n+1}_A(x,y) \to \Ext^{n+1}_B(\iota(x), \iota(y)) \] is injective.
	\end{lemma}
	\begin{proof}
		Let $x, y$ be two objects of $A$, and let $\eta\in \Ext^{n+1}_A(x,y)$. Then $\eta$ is represented by some exact sequence
		\[ 0\to y\overset{d_0}{\to} z_1\overset{d_1}{\to} z_2\overset{d_2}{\to} \cdots\overset{d_n}{\to} z_{n+1}\overset{d_{n+1}}{\to} x\to 0, \] all of whose objects are in $A$. We split this exact sequence as
		\[ 0\to y\overset{d_0}{\to} z_1\overset{d_1}{\to} z_2\overset{d_2}{\to} \cdots\overset{d_n}{\to} \ker d_{n+1}\to 0, \quad 0\to \ker d_{n+1}\to z_{n+1}\to x\to 0. \] 
		Then the first exact sequence represents an element $\xi \in \Ext^n_A(\ker d_{n+1}, y)$. Applying $\Ext_A(-, y)$ to the short exact sequence \[ 0\to \ker d_{n+1}\to z_{n+1}\to x\to 0, \] we obtain a long exact sequence
		\[ \cdots\to \Ext^n_A(z_{n+1}, y)\to \Ext^n_A(\ker d_{n+1}, y)\overset{\delta_A}{\to} \Ext^{n+1}_A(x, y)\to \cdots\] in which $\delta_A(\xi) = \eta$.
		
		Suppose now that $E_{x,y}(\eta) = 0$. We have a commutative diagram with exact rows
		
		\begin{tikzcd}
			 {\Ext^n_A(z_{n+1}, y)} \arrow[r, "p_A"] \arrow[d, "f", "\sim"']     & {\Ext^n_A(\ker d_{n+1}, y)} \arrow[r, "\delta_A"] \arrow[d, "g", "\sim"']     & {\Ext^{n+1}_A(x, y)} \arrow[d, "{E_{x,y}}"]   \\
			{\Ext^n_B(\iota(z_{n+1}),\iota( y))} \arrow[r, "p_B"] & {\Ext^n_B(\iota(\ker d_{n+1}),\iota( y))} \arrow[r, "\delta_B"] & {\Ext^{n+1}_B(\iota(x),\iota( y))}       
		\end{tikzcd}
		in which, by assumption, $f$ and $g$ are isomorphisms, and $E_{x,y}(\eta) = 0$. We have \[0 =E_{x,y}(\eta) = E_{x,y}(\delta_A(\xi)) = \delta_B(g(\xi)),\] so $g(\xi)\in \im p_B$. But then $\xi \in \im p_A$, so $\delta_A(\xi) = \eta = 0$.
		
		It follows that $E_{x,y}$ is injective. 
	\end{proof}
	
	\begin{lemma}\label{lem:OneExtDeadMeansTheNext}
		Let $A$ be an abelian category, and let $x\in A$. Then:
		\begin{enumerate}
			\item Suppose that for some $n>0$, $\Ext_A^n(-, x) = 0$. Then $\Ext^{n+1}_A(-,x) = 0$.
			\item Suppose that for some $n>0$, $\Ext_A^n(x, -) = 0$. Then $\Ext^{n+1}_A(x,-) = 0$.
		\end{enumerate}
	\end{lemma}
	
	\begin{proof}
		We give the proof of the first claim, the second claim is proved very similarly. 
		The idea is much as above:
		Let $y\in A$, and let $\eta\in \Ext^{n+1}(y,x)$ be represented by an exact sequence
		
		\[ 0\to x\overset{d_0}{\to} z_1\overset{d_1}{\to} z_2\overset{d_2}{\to} \cdots\overset{d_n}{\to} z_{n+1}\overset{d_{n+1}}{\to} y\to 0, \] which we can split as 
		\[ 0\to x\overset{d_0}{\to} z_1\overset{d_1}{\to} z_2\overset{d_2}{\to} \cdots\overset{d_n}{\to} \ker d_{n+1}\to 0, \quad 0\to \ker d_{n+1}\to z_{n+1}\to y\to 0. \] 
		Then the first sequence represents an element $\xi\in \Ext^n_A(\ker d_{n+1}, x)$, and applying $\Ext_A$ to the short exact sequence
		$0\to \ker d_{n+1}\to z_{n+1}\to y\to 0$, we obtain a map 
		\[ \delta\colon \Ext^n_A(\ker d_{n+1}, x)\to \Ext^{n+1}(y,x) \] such that $\delta(\xi) = \eta$. But $\Ext^n_A(\ker d_{n+1}, x) = 0$, so $\xi = 0$, and therefore $\eta = 0$.
		
	\end{proof}
	
	Let us now fix some notation. Let $A$ be an abelian category. Given an object \[X^\bullet = \left[\cdots \to X^{k-1}\overset{d_{k-1}}{\to} X^{k}\overset{d_{k}}{\to} \cdots \right]\] in $K^b(A)$, for any $k$, let $\tau_{\le k}(X^\bullet)\to X^\bullet $ be its $k$th right truncation 
	\[\begin{tikzcd}
	\tau_{\le k}(X^\bullet)=\arrow[d] & 	\big[\cdots \arrow[r, "d_{k-1}"] & X^{k-1} \arrow[r, "d_{k-1}"] \arrow[d] & \ker d_k \arrow[r] \arrow[d] & 0 \arrow[r] \arrow[d]        & \cdots\big] \\
	X^\bullet= &	\big[\cdots \arrow[r, "d_{k-1}"] & X^{k-1} \arrow[r, "d_{k-1}"]           & X^{k} \arrow[r, "d_k"]       & X^{k+1} \arrow[r, "d_{k+1}"] & \cdots\big]
	\end{tikzcd}\]

	The functor $\tau_{\le k}$ induces a truncation functor on the bounded derived category $D^b(X)$, which we denote identically. (Context will always make it clear which category we are working in.)
	
	It is clear that $\tau_{\le k}(-)$ is a (non-triangulated!) endofunctor of $D^b(A)$. We note the following useful property of $\tau_{\le k}$ (see \eg \cite[0118]{Stacks}):
	\begin{itemize}
		\item For every $i\le k$, $H^i(\tau_{\le k}(X^\bullet)) = H^i(X^\bullet)$,
		\item For every $i>k$, $H^i(\tau_{\le k}(X^\bullet)) = 0$.
	\end{itemize}
	In particular, for an $X^\bullet \in D^{[m,n]}(A)$, there is a distinguished triangle
	\[ \tau_{\le {n-1}}X^\bullet\to X^\bullet \to H^n(X^\bullet)[-n]{\to}\tau_{\le {n-1}}X^\bullet[1] \]
	in $D^b(A)$.

	We now need a standard result on when inclusions of abelian categories give rise to equivalences of triangulated categories:
	\begin{proposition}\label{prop:IsoDerivedCats}
		Suppose that $A$ is an abelian subcategory of the abelian category $B$, and let $\iota\colon A\to B$ be the inclusion functor. Suppose that for every $n\ge0$, we have $\Ext^n_A(-,-) \cong \Ext^n_B(\iota(-), \iota(-))$. 
		Then there is an equivalence of triangulated categories
		
		\[ D^b(A)\isoto D^b_A(B)\]
	\end{proposition}
	\begin{proof}
		This follows from the proof of \cite[Proposition 3.1.16]{BBD}.
	\end{proof}

		\subsection{Torsion theories and tilting}
	
	\begin{definition}\label{def:TorsionThy}
		Let $\cat A$ be an abelian category.  Following Dickson \cite{Dickson66}, a \emph{torsion theory} in $\cat A$ (sometimes called a \emph{torsion pair}, for instance in \cite{HappelReitenSmalø}) consists of a pair $\mathfrak{T} =(\cat T, \cat F)$ of full additive (not necessarily abelian) subcategories of $\cat A$, with the following properties:
		
		\begin{enumerate}
			\item $\Hom(T, F) = 0$ for all $T\in \cat T$ and all $F\in \cat F$,
			\item If $M\in \cat A$ is such that $\Hom(T, M) = 0 $ for all $T\in \cat T$, then $M\in \cat F$,
			\item If $M\in \cat A$ is such that $\Hom(M, F) = 0 $ for all $F\in \cat F$, then $M\in \cat T$,
			\item If $A \in \cat A$, there are unique objects $\tor(A)\in \cat T, \tf(A) \in \cat F$ such that $\tor(A)\subset A$ and $A/\tor(A)\cong \tf(A)$.
		\end{enumerate}	
	\end{definition}
	One usually calls $\cat T$ the \emph{torsion class} and $\cat F$ the \emph{torsion-free class} \cite[20]{HappelReitenSmalø}.

	Let $\cat A$ be an abelian category with a torsion theory $(\cat T, \cat F)$. In \cite{HappelReitenSmalø}, Happel, Reiten and Smalø showed that a torsion theory in $\cat A$ can be used to define a new abelian category: 
	
	\begin{definition}\label{def:tiltedCategories}
Define the \emph{backward tilt} $\backtilt{\cat A, \mathfrak T} $ of $\cat A$ with respect to the torsion theory $\mathfrak T = (\cat T, \cat F)$ to be the full subcategory of $D^b(\cat A)$ with objects $X^\bullet$ such that \[ H^{-1}(X^\bullet)\in \cat F,\quad H^0(X^\bullet) \in \cat T,\quad H^i(X^\bullet) = 0\textrm{ for } i \ne -1, 0.  \] Similarly, define the \emph{forward tilt}\footnote{There does not seem to be any standard notation for the forward tilt of an abelian category. In the interest of fun, I semi-seriously propose
	the notation $\newtilt{\cat A}$ for the forward tilt of the category $\cat A$. In this way, the forward tilt of $\newtilt{\cat A}$ could be written as $\newtilt{\newtilt{\cat A}}$, and the \emph{backward} tilt of $\cat A$ could be written as $\newbacktilt{\cat A}$. This suggested notation has the disadvantage that rotating the symbol $\cat A$ by $2\pi$ radians just gives $\cat A$ again, so one might be led to suppose that forward-tilting $\cat A$ enough times would give a category isomorphic to $\cat A$ again. This may not be true, but I am unaware of any work in which an abelian category is tilted enough times for this to be an issue.
	}  $\tilt{\cat A, \mathfrak T} $ of $\cat A$ with respect to the torsion theory $\mathfrak T = (\cat T, \cat F)$ to be the full subcategory of $D^b(\cat A)$ with objects $X^\bullet$ such that \[ H^0(X^\bullet)\in \cat F,\quad H^1(X^\bullet) \in \cat T,\quad H^i(X^\bullet) = 0\textrm{ for } i \ne 0,1.  \]	
\end{definition} 
	We can clearly shift $\backtilt{\cat A, \mathfrak{T}}$ by $-1$ to obtain $\tilt{\cat A, \mathfrak{T}}$.
	
We then have
	\begin{proposition}[{\cite[Corollary 2.2]{HappelReitenSmalø}}]
		The categories $\backtilt{\cat A,\mathfrak T}$  and $\tilt{\cat A, \mathfrak{T}}$ are abelian. The pair $(\cat F[1], \cat T)$ is a torsion theory in $\backtilt{\cat A, \mathfrak T}$,and $(\cat F, \cat T[-1])$ is a torsion theory in $\tilt{\cat A, \mathfrak T}$.
	\end{proposition}
	
	\begin{remark}
		Happel, Reiten and Smalø define the tilt of $\cat A$ with respect to $\mathfrak{T}$ to be what we have called the backward tilt.  However, for this paper we shall later find it easier to work with the forward tilt, because then the indices of the nonzero cohomology objects will match with the nonzero sheaf cohomologies of the objects in one of our categories.
	\end{remark}
	
	\begin{remark}
		It is not always true that there is an equivalence $D^b(\tilt{\cat A,\mathfrak T})\isoto D^b(\cat A) $. Sufficient conditions for such an equivalence ($A$ having enough injectives or $\tilt{\cat A,\mathfrak T} $ enough projectives), are given in \cite[Theorem 3.3]{HappelReitenSmalø}.
	\end{remark}

	Let now $\cat A$ be an abelian category with a torsion theory $(\cat T, \cat F)$. Let $A\in \cat A$. We define the \emph{torsion part}, respectively the \emph{torsion-free part} of $A$ to be the objects $\tor(A)\in \cat T $, respectively $\tf(A) \in \cat F$ given by point 4 of \cref{def:TorsionThy}.

	Then we have
	\begin{proposition}\label{prop:TorsThyFunctorial}
		The operations $\tor, \tf$ induce functors $\tor\colon \cat A\to \cat T$, $\tf\colon \cat A\to \cat F$.
		
		Furthermore, if $A^\bullet$ is a complex in $\cat A$, then $\tor(A^\bullet), \tf(A^\bullet)$ are also complexes.
	\end{proposition}
	\begin{proof}
		Let $f\colon A\to B$ be a morphism in $\cat A$. Using the torsion theory, we can write a diagram with exact columns	
		\[\begin{tikzcd}
			\tor(A) \arrow[d, "t_A"] \arrow[r, "\tor(f)", dotted] & \tor(B) \arrow[d, "t_B"] \\
			A \arrow[r, "f"] \arrow[d, "q_A"]                     & B \arrow[d, "q_B"]       \\
			\tf(A) \arrow[r, "\tf(f)", dotted]                    & \tf(B)                  
		\end{tikzcd}\]
		where we need to show the existence of the morphisms $\tor(f), \tf(f)$ making the diagram commute. Consider the composition $q_B\circ f\circ t_A\in \Hom(\tor(A), \tf(B))$: by definition of the torsion theory, this map must be zero, which shows that $\im(f\circ t_A)\subset\ker q_B = \tor(B)$, so we have an induced morphism \[\tor(f)\colon \tor(A)\to \tor(B).\]
		
		On the other hand, the fact that $q_B\circ f\circ t_A =0$ shows that $\im t_A\subset \ker (q_B\circ f)$, so $q_B\circ f$ induces a morphism \[ \tf(f)\colon\tf(A)= A/\tor(A)\to \tf(B). \]
		
		This shows that $\tor, \tf$ are functors.
		
		The claim concerning complexes follows immediately.
	\end{proof}
	
	It follows that, using the complexes to mean their images in $D^b(A)$, then there is a distinguished triangle
	\[ \tor(A^\bullet)\to A^\bullet\to \tf(A^\bullet)\overset{h}{\to}\tor(A^\bullet)[1] \] in $D^b(A)$, and so 
	\[ A^\bullet \isoto \Cone(h[-1]). \]

	\subsection{An aside on complexes of vector spaces}
Here we list a result on complexes of vector spaces that we will have use of later.

\begin{lemma}\label{lem:VectorSpaceComplex}
	Let $V^\bullet$ be a bounded complex of vector spaces. Then there is a quasi-isomorphism
	\[  h\colon V^\bullet\to \bigoplus_i H^i(V^\bullet)[-i] \]

\end{lemma}
\begin{proof}
	This is standard, see\eg \cite[Lemma 2.2.1]{ChenKrause}. 
\end{proof}

We will use this for:
\begin{lemma}\label{lem:complexOfVectorSpaces}
	Let $X$ be a scheme, and suppose that $\shf F^\bullet\in D^b(X)$ has the property that there is a sheaf $\shf G$ such that for every $i\in \Z$, there is a vector space $V^i $ and an isomorphism $\sH^i(\shf F^\bullet) = \shf G \otimes V^i$. 
	
	Assume furthermore that $\Ext^p_X(\shf G, \shf G) = $ for all $p>1$. Then there is a complex $U^\bullet$ of vector spaces and a quasi-isomorphism $\shf F^\bullet \isoto \shf G\otimes U^\bullet$, and for every $i$ we have $H^i(U^\bullet) \isoto V^i$.
\end{lemma}

\begin{proof}
	This is a straightforward argument by induction on the amplitude length of $\shf F^\bullet$.  The claim is clearly true for the case when  $\shf F^\bullet$ has amplitude length 1.
	
	Otherwise, suppose that we have proved the claim for any $\shf G^\bullet\in D^b(X)$ whose amplitude length is at most $k$. Let then $\shf F^\bullet$ have amplitude length $k+1$. We can assume without loss of generality that $\shf F\in D^{[0, k+1]}$ for some $k\ge0$, and consider the distinguished triangle 
	\[ \tau_{\le k} \shf F^\bullet \to \shf F^\bullet\to \sH^{k+1}(\shf F^\bullet)[-k-1]\overset{}{\to} \tau_{\le k} \shf F^\bullet [1].\]
	
	By the induction hypothesis (and the base case), there is a vector space $V^{k+1}$ and a complex $U^\bullet$ of vector spaces such that we can rewrite the above triangle as 
	\[ \shf G\otimes U^\bullet \to \shf F^\bullet \to \shf G\otimes V^{k+1}[-k-1]\overset{f}{\to}\shf G\otimes U^\bullet[1] \]
	which rotates to 
	\begin{equation} \shf G\otimes V^{k+1}[-k-2]\overset{f[-1]}{\to} \shf G\otimes U^\bullet \to \shf F^\bullet \overset{}{\to}\shf G\otimes V^{k+1}[-k-1] .\end{equation}
	
	By \cref{lem:VectorSpaceComplex}, there is a quasi-isomorphism $U^\bullet \to \bigoplus_{i=0}^k V^i[-i]$. Then we can write (in $D^b(X)$) \[\shf G\otimes U^\bullet\isoto \shf G\otimes \bigoplus_{i=0}^k V^i[-i].\] But that implies that
	\[ f[-1] \in \Hom_{D^b(X)}\left(\shf G\otimes V^{k+1}[-k-2],\ \shf G\otimes \bigoplus_{i=0}^k V^i[-i]\right)\]\[ = \bigoplus_{i=0}^k \Ext^{k+2-i}(\shf G\otimes V^{k+1},\ \shf G\otimes V^i) \]
	which vanishes since $\Ext^{k+2-i}(\shf G, \shf G) = 0$. 
	
	So $f = 0$, and since $\shf F^\bullet \isoto\Cone(f)$, we have \[\shf F^\bullet \isoto \left(\shf G\otimes V^{k+1}[-k-1]\right)\oplus \left(\shf G\otimes \bigoplus_{i=0}^k V^i[-i]\right) = \shf G\otimes \bigoplus_{i=0}^{k+1} V^i[-i] ,\] as desired.
	
\end{proof}
	
	\section{Framable sheaves on the projective plane}\label{sec:FramableSheaves}

	\subsection{The category of freely framable sheaves}
	We set $\P^2 = \Proj \C[x,y,z]$.
		Let $L = \{z = 0\}\subset \P^2$, and write $f\colon L \to \P^2$ for the closed embedding.
	\begin{definition}\label{def:FreelyFramedSheaf}
	 Let $\shf F\in \Coh{\P^2}$. 
	If $\shf F$ satisfies both of the following conditions:
	\begin{enumerate}
		\item $\shf F|_L$ is free (we allow $\shf F|_L = 0$),
		\item $\shf F$ is locally free on some neighbourhood of $L$ (similarly, we include the case of $\shf F$ being identically zero in some neighbourhood)
	\end{enumerate}
		we say that $\shf F$ is \emph{freely framable along $L$}, or, for short, that $\shf F$ is \emph{$L$-ff}.
	\end{definition}

	Let $\CohlPTwo$ be the full subcategory of $\Coh{\P^2}$ whose objects are freely framable along $L$.
	\begin{lemma}\label{lem:leftDerivedRestrictions}
		A sheaf $\shf F\in\Coh{\P^2}$ lies in $\CohlPTwo$ if and only if $\mathbb Lf^*\shf F \cong \OO_L^{\oplus n}$ for some $n$ (meaning that $f^*\shf F \cong \OO_L^{\oplus n}$, and that $\mathbb L^if^*\shf F = 0$ for all $i>0$).
	\end{lemma}
	\begin{proof}
		Suppose that $\shf F\in \CohlPTwo$. Then $\mathbb L^if^*\shf F = \sheafTor_{i}^{\OO_{\P^2}}(\OO_L, \shf F)$, where $\sheafTor_i^{\OO_{\P^2}}(-,-)$ denotes the $i$th left derived functor of $(-\otimes_{\OO_{\P^2}}-)$. By assumption, $f^*\shf F = \OO_L^{\oplus n}$ for some $n$, and we must show that $ \sheafTor_{i}^{\OO_{\P^2}}(\OO_L, \shf F)$ vanishes for all $i>0$. Tensor the ideal sheaf sequence
		\[ 0\to \OO_{\P^2}(-1)\overset{\cdot z} {\to}\OO_{\P^2}\to \OO_L\to 0 \] with $\shf F$, giving an exact sequence 
		\[ 0 =\sheafTor_1^{\OO_{\P^2}}(\shf F, \OO_{\P^2})\to \sheafTor_1^{\OO_{\P^2}}(\shf F, \OO_L)\to \shf F(-1)\overset{\cdot z} {\to}\shf F \to \shf F|_L\to 0. \]
		Because $\shf F$ is locally free in some neighbourhood of $L$, the morphism $ \shf F(-1)\overset{\cdot z} {\to}\shf F$ is injective. (Suppose not, then there would be some open set $U$ and a local section $0\ne f\in \shf F(U)$ such that $zf = 0$, but then $f$ would be supported at some point $p\in L$, and the stalk $\shf F_p$ would not be free, a contradiction.) But then \[\mathbb{L}^1f^*\shf F = \sheafTor_{1}^{\OO_{\P^2}}(\OO_L, \shf F) = 0.\] Similarly, we find that $\mathbb{L}^1f^*\shf F(k) = 0$ for all $k$. Therefore, in the exact sequence
		\[ \sheafTor_2^{\OO_{\P^2}}(\shf F, \OO_{\P^2})\to \sheafTor_2^{\OO_{\P^2}}(\shf F, \OO_{L})\to \sheafTor_1^{\OO_{\P^2}}(\shf F(-1), \OO_{\P^2}) \] the first and last term vanish, so $\sheafTor_2^{\OO_{\P^2}}(\shf F, \OO_{L}) = 0$, and similarly (or for dimension reasons) $\sheafTor_i^{\OO_{\P^2}}(\shf F, \OO_{L}) = 0$ for all other $i$.

		In the other direction, suppose that $\shf F$ is a coherent sheaf on $\P^2$ such that $\mathbb Lf^*\shf F \cong \OO_L^{\oplus n}$ for some $n$. We only need to show that $\shf F$ is locally free in some neighbourhood of $L$. The fact that $\sheafTor_{1}^{\OO_{\P^2}}(\OO_L, \shf F) = 0$ means that the sheaf homomorphism $ \shf F\overset{\cdot z}{\to} \shf F(1)$ is injective. Then the local criterion of flatness (see \eg \cite[Lemma 10.3.A]{Har77}) shows that $\shf F$ is locally free in some neighbourhood of every point on $L$, and therefore in a neighbourhood of $L$.
	
	\end{proof}
	\begin{proposition}
		
		 $\CohlPTwo$ is an abelian category.
	\end{proposition}
	\begin{proof}
		It is clear that the zero sheaf $0$ lies in $\CohlPTwo$, so $\CohlPTwo$ has a zero object.
		It is also obvious that $\CohlPTwo$ is closed under direct sums.
		It remains to be shown that kernels and cokernels of morphisms between objects of $\CohlPTwo$ are also in $\CohlPTwo$.
		
		So let $\alpha \colon \shf F \to \shf G$ be a morphism of two $L$-ff sheaves.
		We first consider the cokernel $ \coker \alpha$: Because restriction to $L$ is right exact, $\coker \alpha|_L$ is the cokernel of a morphism of free sheaves on a projective line, and must therefore also be free. Applying Nakayama's Lemma along $L$, we conclude that $\coker \alpha$ is locally free in some neighbourhood of $L$. Therefore $\coker \alpha\in \CohlPTwo$.
		
		Consider then $\ker \alpha$: We first note that $\ker (\alpha|_L)$ is a kernel of a morphism of free sheaves on $L$, so $\ker (\alpha|_L)$ is free. On some neighbourhood $U$ of $L$, $\alpha$ restricts to a morphism of locally free sheaves of constant rank. This means that locally on $U$, $\alpha$ is a morphism of constant rank between locally free sheaves, so $\ker \alpha$ is locally free in a neighbourhood of $L$. Clearly, $\rk (\ker \alpha)|_L = \rk \ker \alpha|_U = \rk \ker (\alpha|_L)$, and the morphism $(\ker \alpha)_L\to \ker (\alpha|_L)$ is surjective. However, a surjective morphism of vector bundles of the same rank on $L\cong\P^1$ must necessarily be an isomorphism. It follows that $\ker \alpha$ is free along $L$.
	\end{proof}
	
	In the abelian category $\CohlPTwo$, let $\CohlPTwo^T$ be the full subcategory of the torsion sheaves, and let $\CohlPTwo^{tf}$ be the subcategory of the torsion-free sheaves.
	\begin{proposition}\label{prop:TorsionTheoryInCoh}
		The pair $\mathfrak{T} \coloneqq (\CohlPTwo^T, \CohlPTwo^{tf})$ is a torsion theory of $\CohlPTwo$.
		
		If $\shf F \in \CohlPTwo^T$, $\supp \shf F \subset \P^2$ is a scheme of finite length \ie $\shf F$ is supported only at a finite (possibly empty) union of points.
	\end{proposition}
	\begin{proof}
		The first claim is obvious. For the second, note that by definition $\dim \supp\shf F \le 1$. But if $\dim \supp \shf F = 1$, then $\supp \shf F \cap L \ne \emptyset$, but this contradicts the definition of $\CohlPTwo$.
	\end{proof}
	
	So we now have our target category. We shall need to demonstrate an additional interesting property, for which the following lemmata will be useful:
	
	\begin{lemma}\label{lem:morphismFromTorfree}
			Suppose that $\shf G\in \Coh{\P^2}$, and that $\shf F\in \Coh{\P^2}$ is torsion-free. If $f\colon \shf G\to \shf F$ is such that $f|_L =0$, then $f = 0$.
	\end{lemma}
	\begin{proof}
		The kernel of $f$ must be a subsheaf of $\shf G$, such that $\supp \ker f = \P^2$, and $\ker f|_L = \shf G|_L$. Suppose that $f\ne 0$, then $\im f$ is a subsheaf of $\shf F$, which must be supported on a closed subscheme of $\P^2$ which does not intersect $L$, i.e., $\im f$ is a skyscraper sheaf if it is nonzero. But there is no skyscraper sheaf that is a subsheaf of $\shf F$. Therefore $\im f = 0$, so $f = 0$.
	\end{proof}
	
	\begin{lemma}\label{lem:NoExtLocfree}
		Let $\shf G\in \CohlPTwo$, and let $\shf F\in \CohlPTwo$ be torsion-free. Then $\Ext^2_{\Coh{\P^2}}(\shf F, \shf G) = 0$.
	\end{lemma}
	
	\begin{proof}
		By Serre duality (see\eg \cite[Theorem 3.12]{Huybrechts06}) we have 
		\[ \Ext^2_{\Coh{\P^2}}(\shf F, \shf G) = \Hom_{\Coh{\P^2}}(\shf G, \shf F(-3))\dual ,\] and it is enough to prove that the latter group is 0. Let $f \in \Hom(\shf G, \shf F(-3))$: Then $f $ factors through the quotient $\shf G/ T_{\shf G}$ of $\shf G$ by its torsion subsheaf, i.e., as \[ \shf G\to \shf G/ T_{\shf G}\overset{f'}{\to} \shf F(-3). \]  But $(\shf G/ T_{\shf G})|_L$ is free, so $f'|_L = 0 $. Then, by \cref{lem:morphismFromTorfree}, $f' = 0$, so $f = 0$. Thus $\Hom_{\Coh{\P^2}}(\shf G, \shf F(-3))\dual = 0$.
	\end{proof}

	\subsection{Cohomological properties of sheaves in $\CohlPTwo$}

\begin{lemma}\label{lem:Cohomologicalities}\label{lem:CohomVanishing}
	Suppose that $\shf F\in \CohlPTwo$, and let $T_{\shf F}$ be its torsion subsheaf. Then:
	\begin{itemize}
		\item $H^0(\P^2, T_{\shf F}) =H^0(\P^2, \shf F(p))$ for all $p\le 1$,
		\item $H^1(\P^2, \shf F(p)) = 0$ for all $p\ge 0$,
		\item $H^2(\P^2, \shf F(p)) = 0$ for all $p\ge -2$.
	\end{itemize}
\end{lemma}

\begin{proof}
	Let $p\in \Z$, and consider the short exact sequence 
	\[ 0\to T_{\shf F}(p)\to \shf F(p)\to (\shf F/T_{\shf F})(p)\to 0, \] inducing a long exact sequence
	\begin{align*}
		0\to &H^0(\P^2, T_{\shf F}(p))\to H^0(\P^2, \shf F(p))\to H^0(\P^2, (\shf F/T_{\shf F})(p))\to \\
		&H^1(\P^2, T_{\shf F}(p))\to H^1(\P^2, \shf F(p))\to H^1(\P^2, (\shf F/T_{\shf F})(p))\to \\
		&H^2(\P^2, T_{\shf F}(p))\to H^2(\P^2, \shf F(p))\to H^2(\P^2, (\shf F/T_{\shf F})(p))\to 0.
	\end{align*}
	First, since $\dim \supp T_{\shf F} = 0 $, we clearly have $H^1(\P^2, T_{\shf F}(p)) = H^2(\P^2, T_{\shf F}(p)) = 0$ and $H^0(\P^2, T_{\shf F}(p)) = H^1(\P^2, T_{\shf F})$ for all $p$. By the proof of \cite[Lemma 2.3]{Nakajimabook}, $H^0(\P^2, (\shf F/T_{\shf F})(p)) = 0$ for all $p<0$, which proves the first point.
	
	It now follows that $H^k(\P^2, \shf F(p)) \isoto H^k(\P^2, (\shf F/T_{\shf F})(p))$ for all $k\ge 1$, and since $\shf F/T_{\shf F}$ is torsion-free, the second two points also follow from \cite[Lemma 2.3]{Nakajimabook}.
\end{proof}

Of course, since $\dim \P^2 = 2$, $H^k(\P^2, \shf F) = 0$ for all $k\ge 3$.

\begin{corollary}\label{cor:MultByZIsIso}
	Let $\shf F\in \CohlPTwo$.
	For any $k$, the morphism $H^k(\P^2, \shf F(-2))\overset{\cdot z}{\to}H^k(\P^2, \shf F(-1))$ is an isomorphism.
\end{corollary}
\begin{proof}
	Since $\shf F|_L \isoto \OO_{L}^{\oplus r}$ for some $r$ and $\shf F$ is locally free in some neighbourhood of $L$, tensoring the ideal sheaf sequence of $\OO_L$ by $\shf F(-1)$ gives a short exact sequence
	\[ 0\to \shf F(-2){\overset{\cdot z}{\to}} \shf F(-1)\to \OO_L(-1)^{\oplus r}\to 0.\]
	Taking the long exact sequence in sheaf cohomology and using \cref{lem:Cohomologicalities}, one immediately reaches the conclusion.
\end{proof}

\subsection{Ext functors on the category of freely framable sheaves}
\begin{proposition}\label{prop:ExtsAreTheSame}
		For every $n\ge 0$ and for every $\shf F, \shf G \in \CohlPTwo$, we have
			
		\[ \Ext^n_{\CohlPTwo}(\shf F, \shf G) = \Ext^n_{\Coh{\P^2}}(\shf F, \shf G) .\]
\end{proposition}
\begin{proof}
	By definition of $\CohlPTwo$, the claim holds for $n = 0$.
	
	Let us first prove the Proposition for $n = 1$: we need to show that, for every short exact sequence
			\begin{equation}\label{eqn: firstExtensions} 0\to \shf F \to \shf G \to \shf H\to 0 \end{equation} 
			with $\shf F, \shf H\in \CohlPTwo$, we also have $\shf G\in \CohlPTwo$; this follows immediately from \cref{lem:leftDerivedRestrictions} and the fact that an extension of a free sheaf on $\P^1$ by a free sheaf must again be free.

			We now move to $n = 2$. Let $\shf F, \shf G \in \CohlPTwo$. It follows from \cref{lem:InjectiveExts} that the homomorphism \[ \Ext^2_{\CohlPTwo}(\shf F, \shf G) \to \Ext^2_{\Coh{\P^2}}(\shf F, \shf G) \] is injective, we show that it is also surjective.
			
			 Let $T_\shf F$ be the torsion subsheaf of $\shf F$, so that there is a short exact sequence (in $\CohlPTwo$)
			\begin{equation}\label{eq:torsionExactSequence} 0 \to T_{\shf F}\to \shf F\to \shf F/T_{\shf F}\to 0 .\end{equation}
			
			Since $\shf F/T_{\shf F} $ is torsion-free, $\Ext^2_{\Coh{\P^2}}(\shf F/T_\shf F, \shf G) = 0$ by \cref{lem:NoExtLocfree}. Then, by \cref{lem:InjectiveExts}, $\Ext^2_{\CohlPTwo}(\shf F/T_\shf F, \shf G) = 0$.
			
			Therefore, applying $\Ext_{\Coh{\P^2}}$ to \eqref{eq:torsionExactSequence}, we obtain an exact sequence
			\[ 0\to \Ext^2_{\Coh{\P^2}}(\shf F, \shf G)\to \Ext^2_{\Coh{\P^2}}(T_\shf F, \shf G)\to \Ext^3_{\Coh{\P^2}}(\shf F/T_\shf F, \shf G)\to 0. \] But by \cref{lem:OneExtDeadMeansTheNext}, $\Ext^3(\shf F/T_\shf F, \shf G) = 0$, so in fact
			\[ \Ext^2_{\Coh{\P^2}}(\shf F, \shf G)= \Ext^2_{\Coh{\P^2}}(T_\shf F, \shf G) .\] Using \cref{lem:InjectiveExts} again, we see that this argument also works in $\CohlPTwo$, so we also have 	\[ \Ext^2_{\CohlPTwo}(\shf F, \shf G)= \Ext^2_{\CohlPTwo}(T_\shf F, \shf G) .\]
			
			Consider now the fact that $T_\shf F$ is a coherent skyscraper sheaf: This means that there is for some $m>0$ a short exact sequence
			
			\[ 0\to \shf V\to \OO_{\P^2}^{\oplus m}\to T_\shf F\to 0 .\] Because $\OO_{\P^2}^{\oplus m}$ and $T_\shf F$ are both elements of $\CohlPTwo$, so is $\shf V$.
			
			Applying $\Ext_\CohlPTwo$ and $\Ext_{\Coh{\P^2}}$, we obtain a commutative diagram with exact rows
			
			\begin{equation}
		\begin{tikzcd}[column sep= tiny]
			{\Ext^1_{\CohlPTwo}(\OO_{\P^2}^{\oplus m}, \shf G)} \arrow[d, equal] \arrow[r] & {\Ext^1_{\CohlPTwo}(\shf V, \shf G)} \arrow[d, equal] \arrow[r] & {\Ext^2_{\CohlPTwo}(T_\shf F, \shf G)} \arrow[d] \arrow[r] & {\Ext^2_{\CohlPTwo}(\OO_{\P^2}^{\oplus m}, \shf G)} \arrow[d] \\
			{\Ext^1_{\Coh{\P^2}}(\OO_{\P^2}^{\oplus m}, \shf G)} \arrow[r] \arrow[r]                      & {\Ext^1_{\Coh{\P^2}}(\shf V, \shf G)} \arrow[r]                       & {\Ext^2_{\Coh{\P^2}}(T_\shf F, \shf G)} \arrow[r]           & {\Ext^2_{\Coh{\P^2}}(\OO_{\P^2}^{\oplus m}, \shf G)}          
		\end{tikzcd}
			\end{equation}
			
			but we have \[\Ext^2_{\Coh{\P^2}}(\OO_{\P^2}^{\oplus m}, \shf G) = H^2(\P^2, \shf G)^{\oplus m},\quad \Ext^1_{\Coh{\P^2}}(\OO_{\P^2}^{\oplus m}, \shf G) = H^1(\P^2, \shf G)^{\oplus m},\] both of which vanish by \cref{lem:CohomVanishing}. By our proof for $\Ext^1$ and \cref{lem:InjectiveExts}, it follows that $\Ext^2_{\CohlPTwo}(\OO_{\P^2}^{\oplus m}, \shf G) = \Ext^1_{\CohlPTwo}(\OO_{\P^2}^{\oplus m}, \shf G) = 0$.
			
			But then we have \[ \Ext^2_{\Coh{\P^2}}(\shf F, \shf G)= \Ext^2_{\Coh{\P^2}}(T_\shf F, \shf G) =  \Ext^2_{\CohlPTwo}(T_\shf F, \shf G) = \Ext^2_{\CohlPTwo}(\shf F, \shf G)\] as intended.
			
			It remains to show that $\Ext^n_{\CohlPTwo}(\shf F, \shf G) = \Ext^n_{\Coh{\P^2}}(\shf F, \shf G) = 0$ for all $n\ge 3$, but this follows from repeated applications of \cref{lem:InjectiveExts}.

\end{proof}

	This is an extremely useful property of the category $\CohlPTwo$, because it allows us to prove

	\begin{proposition}\label{prop:EquivOfDerivedCats}
		Let $D^b_\CohlPTwo(\Coh{\P^2})$ be the full subcategory of $D^b(\Coh{\P^2})$ given by the objects whose cohomology objects all lie in $\CohlPTwo$. Then there is an equivalence of categories
		
		\[ D^b_\CohlPTwo(\Coh{\P^2})\isoto D^b(\CohlPTwo) .\]
	\end{proposition}
	
	\begin{proof}
		This follows from \cref{prop:IsoDerivedCats} and \cref{prop:ExtsAreTheSame}.
	\end{proof}

	\section{Modules of the ADHM algebra}\label{sec:ADHMModules}
		Let $Q = (Q_0, Q_1)$ be the ADHM quiver 
		\begin{equation}\label{diag:ADHM} \begin{tikzcd}
			\rho_\infty \arrow[r, "\iota", bend left] & \rho_0 \arrow[l, "\overline \iota", bend left] \arrow["b_1"', loop, distance=2em, in=125, out=55] \arrow["b_2"', loop, distance=2em, in=305, out=235]
		\end{tikzcd} \end{equation}
	with $Q_0 = \{\rho_\infty, \rho_0\}$ the set of vertices, $Q_1 = \{\iota, \ol \iota, b_1, b_2\}$ the set of arrows.
	
	Let \[\Pi =\C Q/([b_1, b_2]+\iota\overline{\iota})\] be the \emph{ADHM algebra} on $Q$, where $[b_1, b_2] \coloneqq b_1b_2-b_2b_1$. 
	We denote the category of finite-dimensional $\Pi$-modules by $\Pimod$. 
	The datum of a $\Pi$-module $M$ can be written as a tuple
	\[ M = (M_\infty, M_0, i,j, B_1, B_2), \] where $M_\infty, M_0$ are vector spaces at the corresponding vertices, and \[i\colon M_\infty\to M_0,\quad j\colon M_0\to M_\infty,\quad B_1\colon M_0\to M_0,\quad B_2\colon M_0\to M_0\] are linear maps corresponding to $\iota, \overline{\iota}, b_1, b_2$ respectively, so that $ij +[B_1, B_2] = 0$. Given a module $M\in \Pimod$, we define its \emph{dimension vector} as $\dim M = (\dim M_\infty, \dim M_0)$.

	\begin{definition}\label{def:infGenModule}
		We say that a $\Pi$-module $M$ is \emph{$\infty$-generated} if, for any submodule $N\subset M$ with $N_\infty = M_\infty$, we have $N= M$.
		
		Any $\Pi$-module $M$ has a largest $\infty$-generated submodule $M^\infty$, namely the intersection of all submodules $N\subset M$ for which $N_\infty = M_\infty$.
		
	\end{definition}
	
	\begin{remark}
		Our definition of an $\infty$-generated $\Pi$-module is equivalent to what is often called a \emph{stable} $\Pi$-module, for instance in \cite{Nakajimabook}. We choose to use different terminology to emphasize that the category of $\infty$-generated modules can be defined without referring to a stability condition. (This was also remarked upon in \cite{CIK18}.)
	\end{remark}

	\begin{definition}
		Define \[ \Pimodinf \] as the full subcategory of $ \Pimod$ consisting of all $\infty$-generated $\Pi$-modules.
		
		Define \[ \Pimodtor \] as the full subcategory of  $ \Pimod$ consisting of all $\Pi$-modules $M$ for which $M_\infty = 0$.
	\end{definition}
	
	\begin{proposition}\label{prop:torsTheoryModules}
		The pair $\mathfrak{S} = (\Pimodinf, \Pimodtor)$ form a torsion theory of the category $ \Pimod$.
	\end{proposition}
	\begin{proof}
		We check the requirements in \cref{def:TorsionThy} one by one. 
		For the first, let $M \in \Pimodinf$, $N\in\Pimodtor$. Let $f\colon M\to N$ be a homomorphism. Then $f(M_\infty) = 0$, and because $M$ is $\infty$-generated, $f(M) = 0$.
		For the second, suppose that $N$ is a $\Pi$-module such that $\Hom(M, N) = 0$ for all $M\in \Pimodinf$. This means that any $\infty$-generated submodule of $N$ is zero, and so $N\in \Pimodtor$.
		Third, suppose that $M$ is a $\Pi$-module such that $\Hom(M, N) = 0$ for all $N\in \Pimodtor$. Then $M$ must be $\infty$-generated, for if not, the quotient $M'$ of $M$ by its $\infty$-generated submodule would be a nonzero object of $\Pimodtor$, and this quotient morphism would be a nonzero element of $Hom(M, M')$.
		Finally, given any $M\in \Pimod$, the $\infty$-generated submodule $M^\infty$ of $M$ and the quotient $M/M^\infty$ are the unique objects required by point (4) of \cref{def:TorsionThy}.
	\end{proof}
	
	\begin{remark}
		The category $\Pimod$ has another natural torsion theory. Let us say that a finite-dimensional $\Pi$-module $M$ is \emph{$\infty$-cogenerated} if there is no nonzero submodule $0\subsetneq N\subset M$ for which $\dim N_\infty = 0$. One can then define the category $\Pimod_{\mathrm{co}-\infty}$ of $\infty $-cogenerated modules, and easily show that $(\Pimodtor,\Pimod_{\mathrm{co}-\infty})$ is another torsion theory for $\Pimod$. Indeed, the triple 
		\[ (\Pimodinf, \Pimodtor, \Pimod_{\mathrm{co}-\infty}) \] is what is sometimes called a \emph{tilting-cotilting triple} or \emph{TTF} triple, a concept originally defined in \cite{Jans65}, to which we refer for more about this notion. (We also remark that the subcategories $\Pimodinf, \Pimod_{\mathrm{co}-\infty}$ are not disjoint.)
	\end{remark}

	\section{Functors on the derived categories}\label{sec:theFunctors}

	In this section, we shall prove \cref{thm:mainIntro} by constructing functors 
	\begin{align} \phi&\colon D^b(\CohlPTwo)\to D^b(\Pimod),\\
		\psi&\colon D^b(\Pimod)\to  D^b(\CohlPTwo) \end{align}
		
	and showing that they are mutually inverse.
	
	We shall construct the functors on the level of chain complexes. They are to a large extent given by adapting the constructions of \cite{Nakajimabook} to work with derived categories, but there are several subtleties.
	
	\subsection{The basic cases}\label{sec:basics}
	The simplest blocks of our construction are given by the objects contained in the subcategories appearing in the torsion theories $\mathfrak{S}$ and $\mathfrak{T}$, we investigate those here. 
	Much of the material in this subsection is adapted from \cite[Chapter 2]{Nakajimabook}.
	
	\begin{definition}\label{eq:simpleModuleComplex}
		Let $M = (V, W, i,j, B_1, B_2)\in \Pimod$. Define a complex (c.f. \cite[Lemma 2.6]{Nakajimabook}) as
\begin{equation}
C^\bullet_M = \left[0\to \OO_{\P^2}(-1)\otimes V \overset{a}{\to} \OO_{\P^2}\otimes \left((V)^{\oplus 2}\oplus W\right)\overset{b}{\to}\OO_{\P^2}(1)\otimes V\to 0\right] \end{equation}
	by setting \[a = \begin{pmatrix}zB_1- x \\zB_2-y \\zj\end{pmatrix} \qquad b= \big(-(zB_2-y), \quad zB_1-x\quad zi\big).\]
	
	We choose the grading such that the nonzero objects in $C^\bullet_M$ have grades respectively $-2, -1, 0$\ie \[C^{-2}_M = \OO_{\P^2}(-1)\otimes V,\quad C^{-1}_M =\OO_{\P^2}\otimes \left((V)^{\oplus 2}\oplus W\right), \qquad  C^{0}_M = \OO_{\P^2}(1)\otimes V.\]
		\end{definition} 
	Set $\Omega$ to be the cotangent sheaf on $\P^2$. Let $p_1, p_2\colon \P^2\times \P^2\to \P^2$ be the projections on the first and second factors respectively. There is an exact sequence (see \eg \cite[p. 21]{Nakajimabook})
	\begin{equation}\label{eqn:BeilinsonResn} 0\to \bigwedge^2(p_1^*\OO_{\P^2}(-1)\otimes p_2^*\Omega(1)))\to p_1^*\OO_{\P^2}(-1)\otimes p_2^*\Omega(1)\to \OO_{\P^2\times \P^2}\to \OO_{\Delta}\to 0, \end{equation} where $\Delta\subset \P^2\times \P^2$ is the diagonal. This is a resolution of $\OO_{\Delta}$.
	
	\begin{definition}\label{def:DiagRes}
		Let $D^\bullet = \left[\bigwedge^\bullet(\OO_{\P^2}(-1)\boxtimes \Omega(1))\right]$ be the complex of $\OO_{\P^2\times \P^2}$-modules formed by the first three nonzero terms in \vref{eqn:BeilinsonResn}.
	\end{definition}
	
	Because ${p_1}_*(\OO_{\Delta}\otimes {p_2}^*\shf F)\isoto \shf F$ for any coherent sheaf $\shf F$, it follows that in $D^b(\Coh{\P^2})$, we have $\R{p_1}_* (D^\bullet {p_2}^*\otimes \shf F) \isoto \shf F$. (Note that we do not need to left derive the tensor product since all terms of $D^\bullet$ are locally free sheaves, nor do we need to left derive $p_2^*$, since it is exact.)
	 
	Nakajima shows in \cite[Section 2.1]{Nakajimabook} that for every $i$, we can write the complexes $\R^i{p_1}_* (D^\bullet \otimes \shf F) $ as 
	\[ E_i(\shf F)\coloneqq \R^i{p_1}_* (D^\bullet \otimes \shf F) = \big[0\to \OO_{\P^2}(-1)\otimes H^i(\P^2, \shf F(-2))\to\]\[\to \OO_{\P^2}\otimes H^i(\P^2, \shf F\otimes \Omega(1))\to \OO_{\P^2}(1)\otimes H^i(\P^2, \shf F(-1))\big] ,\] we prove a generalisation of Nakajima's result in \cref{lem:SheafHyperCohom}. We set the degrees of the nonzero terms in each $E_i(\shf F) $ to be $i-2, i-1, i$.

	Then we have the two following base cases:
	\begin{proposition}\label{prop:basicTorfree}
	Let $M\in \Pimodinf$. Then the complex $C^\bullet_M$ has nonzero cohomology only possibly in the middle. Let $\shf F =\sH^{-1}(C^\bullet_M)$ be this cohomology object. Then $\shf F\in \CohlPTwo^{tf}$. Furthermore, $ E_0(\shf F) = E_2(\shf F)=  0$, and there is an isomorphism of complexes
		\[ E_1(\shf F) \isoto C^\bullet_M[-1]. \] This gives an equivalence of additive categories $\Pimodinf\isoto \CohlPTwo^{tf}$, with the property that there are isomorphisms $M_0\isoto H^1(\P^2, \shf F(-1))$ and $\shf F|_L\isoto \OO_{L}\otimes M_\infty$.
	\end{proposition}
	\begin{proof}
		This is \cite[Theorem 2.1]{Nakajimabook}. (The functoriality is not explicitly remarked upon in \emph{loc.cit}, but it follows easily from the construction.) \footnote{Nakajima's result is slightly more specific, in that he works with somewhat different objects. In particular, Nakajima uses the term \emph{framed sheaf} to denote a pair $(\shf F, f_{\shf F})$, where $\shf F\in \CohlPTwo^{tf}$ and  $f_{\shf F}$ is a choice of isomorphism $\shf F|_L\isoto \OO_{L}\otimes M_\infty$, and he considers (in our terminology) modules $M$ of $\Pi$ not up to isomorphism, but up to isomorphisms that preserve $M_\infty$. \Cref{prop:basicTorfree} follows from relaxing his notions of isomorphism to match ours.}
	\end{proof}
	
		\begin{proposition}\label{prop:basicTorsion}
		Let $M\in \Pimodtor$. Then the complex $C^\bullet_M$ has nonzero cohomology only possibly at the end. Let $\shf F =\sH^0(C^\bullet_M)$ be this cohomology object. Then $\shf F\in \CohlPTwo^{T}$. Furthermore, $ E_1(\shf F) = E_2(\shf F)=  0$, and there is an isomorphism of complexes
		\[ E_0(\shf F) \isoto C^\bullet_M. \] This gives an equivalence of additive categories $\Pimodtor\isoto \CohlPTwo^{T}$, with the property that there is an isomorphism $M_0\isoto H^0(\P^2, \shf F)$.	
	\end{proposition}
	
	\begin{proof}
		The complex $C^\bullet_M$ can be written as
		\[ \left[0\to \OO_{\P^2}(-1)\otimes V \overset{a}{\to} \OO_{\P^2}\otimes V^{\oplus 2}\overset{b}{\to}\OO_{\P^2}(1)\otimes V\to 0\right] \]
		with $a =\begin{pmatrix}zB_1- x \\zB_2-y\end{pmatrix}, \quad b= \big(-(zB_2-y), \quad zB_1-x\big)$.  Consider $V$ as a $\C[x,y]$-module by setting $x\cdot V= B_1\cdot V$ and $y\cdot V = B_2\cdot V$. By considering the category of finite-dimensional $\C[x,y]$-modules as the category of torsion sheaves on ${\A^2} = {\P^2\setminus L}$ and extending by zero to all of $\P^2$, we obtain a torsion sheaf $\shf F$ on $\P^2$, and then $C^\bullet_M$ is nothing but the Koszul resolution of this sheaf. Since $\shf F$ is torsion, $E_1(\shf F)$ and $E_2(\shf F)$ must vanish. To prove the equivalence of categories, it is enough to note that taking the Koszul resolution is functorial.
	\end{proof}

		\subsection{From $\Pi$-modules to freely framable sheaves.} 
		We now move to unify \cref{prop:basicTorfree,prop:basicTorsion} with the language of derived categories. First, we construct a functor $K^b(\Pimod)\to K^b(\CohlPTwo)$.
		
	Let $M^\bullet \in K^b(\Pimod)$. This means that we can write $M^\bullet$ as a tuple $M^\bullet =(W^\bullet, V^\bullet, i^\bullet,j^\bullet, B_1^\bullet ,B_2^\bullet)$, where $W^\bullet, V^\bullet$ are chain complexes of vector spaces, and \[i^\bullet\colon W^\bullet\to V^\bullet,\quad j^\bullet\colon V^\bullet\to W^\bullet,\quad  B_1^\bullet, B_2^\bullet\in \End(V^\bullet)\] are morphisms of complexes satisfying the relation \[ i^\bullet j^\bullet + [B_1^\bullet, B_2^\bullet] = 0.\]
	
	Consider then the following double complex:
	
	\[ C^{\bullet, \bullet}_{M^\bullet} = (C^{p,q}_{M^\bullet})_{p\in \{-2, -1, 0\}, q\in \Z}=\]\[\coloneqq \left[0\to \OO_{\P^2}(-1)\otimes V^\bullet \overset{a^\bullet}{\to} \OO_{\P^2}\otimes \left((V^\bullet)^{\oplus 2}\oplus W^\bullet\right)\overset{b^\bullet}{\to}\OO_{\P^2}(1)\otimes V^\bullet\to 0\right]\]
	with the morphisms $a^\bullet,b^\bullet$ given respectively by 
	\[ a^\bullet= \begin{pmatrix}zB_1^\bullet- x \\zB_2^\bullet-y \\zj^\bullet\end{pmatrix} \qquad b^\bullet = \big(-(zB_2^\bullet-y), \quad zB_1^\bullet-x\quad zi^\bullet\big),\]
	i.e., for every $q\in \Z$ we have $ C^{\bullet, q}_{M^\bullet} = C^\bullet_{M^q}$.
	
	We then have:
	
	\begin{lemma}\label{lem:complexisFramed}
		\begin{enumerate}
			\item The morphism $a^\bullet$ is injective.
			\item $H^0_\rightarrow( C^{\bullet, \bullet}_{M^\bullet})$, the cokernel of $b^\bullet$, is a complex of sheaves in $ \Pimodtor$.
			\item $H^{-1}_\rightarrow( C^{\bullet, \bullet}_{M^\bullet})= \ker b^\bullet/\im a^\bullet$ is a complex of sheaves in $\Pimodinf$.
		\end{enumerate}
	\end{lemma}
	
	\begin{proof}
		The first statement is shown on the level of $\Pi$-modules in \cite[Lemma 2.6 (a)]{Nakajimabook}, and carries over to complexes immediately.
		We also prove the second statement on the level of $\Pi$-modules.  So let $M\in \Pimod$, and let $M^\infty$ be its $\infty$-generated submodule. We then have a short exact sequence
		\[ 0\to M^\infty\to M\to M/M^\infty\to 0 ,\] where $M^\infty\in \Pimodinf$, and $K \coloneqq M/M^\infty\in \Pimodtor$. Let us write 
		\[ M^\infty = (W^\infty, V^\infty, i^\infty,j^\infty, B_1^\infty,B_2^\infty), \quad K = (W^K, V^K, i^K,j^K, B_1^K,B_2^K) ,\]
		and the induced morphisms in the complexes $C^\bullet_{M^\infty}, C^\bullet_K$ as $a^\infty, b^\infty, a^K, b^K$. We then have a short exact sequence of complexes
		\[ 0\to C^\bullet_{M^\infty}\to C^\bullet_M\to  C^\bullet_K\to 0, \] or, when written out, a double complex with exact columns
		
		\begin{tikzcd}
			& 0 \arrow[d]                                                    & 0 \arrow[d]                                                                       & 0 \arrow[d]                                       &   \\
			0 \arrow[r] & \OO_{\P^2}(-1)\otimes V^\infty \arrow[r, "a^\infty"] \arrow[d] & \OO_{\P^2}\otimes \left((V^\infty)^{\oplus 2} \oplus W^\infty\right) \arrow[r, "b^\infty"] \arrow[d] & \OO_{\P^2}(1)\otimes V^\infty \arrow[d] \arrow[r] & 0 \\
			0 \arrow[r] & \OO_{\P^2}(-1)\otimes V \arrow[r, "a"] \arrow[d]               & \OO_{\P^2}\otimes \left((V)^{\oplus 2} \oplus W\right) \arrow[r, "b"] \arrow[d]                  & \OO_{\P^2}(1)\otimes V \arrow[d] \arrow[r]        & 0 \\
			0 \arrow[r] & \OO_{\P^2}(-1)\otimes V^K \arrow[r, "a^K"] \arrow[d]           & \OO_{\P^2}\otimes \left((V^K)^{\oplus 2} \oplus W^K\right) \arrow[r, "b^K"] \arrow[d]           & \OO_{\P^2}(1)\otimes V^K \arrow[d] \arrow[r]      & 0 \\
			& 0                                                              & 0                                                                                 & 0                                                 &  
		\end{tikzcd},
		
		inducing (using part (a)) an exact sequence
		
		\begin{multline*} 0\to \ker b^\infty/\im (a^\infty)\to \ker b/\im a\to \ker b^K/\im (a^K)\to\\ \to \coker b^\infty\to \coker b\to \coker b^K\to 0 .\end{multline*}
		
		By definition, $W^K = 0$, which allows us to compute that $\ker b^K/ \im (a^K) = 0$ and $\coker b^K|_{L} = 0$. Furthermore, because $M^\infty$ is $\infty$-generated, it follows from \cref{prop:basicTorfree} that $ \coker b^\infty = 0$. This implies points (2) and (3).
	
	\end{proof}
	
	We also need:
	\begin{lemma}\label{lem:PsiIsExact}
		The assignment $M^\bullet\to \Tot(C^{\bullet, \bullet}_{M^\bullet}))$ induces an exact functor $\psi'\colon K^b(\Pimod)\to K^b(\Coh{\P^2})$.
	\end{lemma}
	\begin{proof}
		This is clear from construction.
	\end{proof}
	
	This means that $\psi'$  induces a functor $\psi\colon D^b(\Pimod)\to D^b(\Coh{\P^2})$.

	This is a promising result; however, we'd like it to induce a functor $D^b(\Pimod)\to D^b(\CohlPTwo)$. Given $M^\bullet\in K^b(\Pimod)$, \textit{a priori}, $C^{\bullet,\bullet}$ is not a double complex of objects in $\CohlPTwo$. But we have:
	
	\begin{lemma}\label{lem:QisFramedSubcat}
		Let $M^\bullet \in K^b(\Pimod)$.
		 For every $k$, the cohomology object $\sH^k(\Tot(C^{\bullet, \bullet}_{M^\bullet}))$ of the double complex $C^{\bullet,\bullet}_{M^\bullet}$ lies in $\CohlPTwo$.
	\end{lemma}
	\begin{proof}
		Let us write out the double complex $C^{\bullet, \bullet}_{M^\bullet}$:
				\[ C^{\bullet, \bullet}_{M\bullet} = 	\left[\begin{tikzcd}
						 \vdots \arrow[d]                                                    & \vdots \arrow[d]                                                                       & \vdots \arrow[d]                                         \\
						 \OO_{\P^2}(-1)\otimes V^{k-1}_M \arrow[r] \arrow[d] & \OO_{\P^2}\otimes \left((V^{k-1}_M)^{\oplus 2} \oplus W^{k-1}_M\right) \arrow[r] \arrow[d] & \OO_{\P^2}(1)\otimes V^{k-1}_M \arrow[d]  \\
						 \OO_{\P^2}(-1)\otimes V^{k}_M \arrow[r] \arrow[d]               & \OO_{\P^2}\otimes \left((V^{k}_M)^{\oplus 2} \oplus W^{k}_M\right) \arrow[r] \arrow[d]                  & \OO_{\P^2}(1)\otimes V^{k}_M  \arrow[d]   \\					
						 \vdots                                                              & \vdots                                                                                & \vdots                                                
					\end{tikzcd}\right] .\]
		Then consider the spectral sequence $(''E_r, d_r)_{r\ge 0}$ associated to $C^{\bullet,\bullet}_{M^\bullet}$ and converging to $(\sH^k(\Tot(C^{\bullet, \bullet}_{M^\bullet})))_{k\in \Z}$ (see \cite[Tag 0132]{Stacks} for its definition and properties): The first page of this spectral sequence is given by taking the horizontal cohomology objects, so we have 
			\[ ''E^{p,q}_1 = H^p_\rightarrow(C^{\bullet, q})  .\] By \cref{lem:complexisFramed}, all objects on this page lie in $\CohlPTwo$. Again by \cite[Tag 0132]{Stacks}, this implies that for every $k$, $\sH^k(\Tot(C^{\bullet, \bullet}_{M^\bullet}))\in \CohlPTwo$. 
	\end{proof}

	This enables us to prove:
	\begin{lemma}\label{lem:defShf}
	The functor $\psi'\colon M^\bullet \mapsto \left(\Tot(C^{\bullet, \bullet})\right)$ induces a triangulated functor $\psi \colon D^b(\Pimod)\to  D^b(\CohlPTwo)$.
	\end{lemma}
	\begin{proof}
		By \cref{lem:QisFramedSubcat} and \cref{lem:PsiIsExact}, $\psi'$ induces a triangulated functor $D^b(\Pimod)\to D^b_{\CohlPTwo}(\Coh{\P^2})$. Combining this functor with the equivalence $D^b_{\CohlPTwo}(\Coh{\P^2})\isoto D^b(\CohlPTwo)$ from \cref{prop:EquivOfDerivedCats} gives the conclusion.
	\end{proof}

	\subsection{From freely framable sheaves to $\Pi$-modules.}\label{sec:buildingPhi}
	We shall now move in the other direction, again defining our functor on the level of complexes.

	\begin{proposition}\label{prop:PhiExists}
		There exists a functor $\phi\colon D^b(\CohlPTwo)\to D^b(\Pimod)$.
	\end{proposition}
	The proof will require a few intermediate results.
	
	But let us start by taking a complex $\shf F^\bullet$ of freely framable $\OO_{\P^2}$-modules.
	Our strategy is to construct a very specific double complex of $\OO_{\P^2}$-modules whose totalisation is quasi-isomorphic to $\shf F^\bullet$, and then to carefully analyse the terms of this double complex in order to construct complexes of vector spaces $V^\bullet, W^\bullet$ and appropriate chain morphisms that together weld into a complex of $\Pi$-modules. In many ways, our strategy is an adaptation of \cite[Chapter 2]{Nakajimabook} to also work in the derived categories, but making it work properly introduces some additional hurdles.

	In light of \cref{cor:MultByZIsIso}, it will be useful to work at first with $\shf F^\bullet(-1)$, not $\shf F^\bullet$.

	Recall the complex $D^\bullet$ from \cref{def:DiagRes}. Taking the tensor product over $\OO_{\P^2\times \P^2}$ with $p_2^*\shf F^\bullet(-1)$ gives a double complex
	\[ \mathcal K^{\bullet}_\bullet = (\mathcal K^{q}_p)_{p\in \{-2,-1,0\}, q\in \Z}\qquad \textrm{with} \] 
	\[ \mathcal K^{q}_p \coloneqq D^p\otimes p_2^*(\shf F^q(-1)). \]
	As in \cref{sec:basics}, since ${p_1}_*(\OO_{\Delta}\otimes p_2^*\shf F^\bullet) \isoto \shf F^\bullet$, and $D^\bullet$ is a (shifted) resolution of $\OO_{\Delta}$,  it follows immediately that \[ \R p_{1*}\operatorname{Tot}\left(D^\bullet\otimes p_2^*(\shf F^\bullet(-1))\right) = \shf F^\bullet(-1) \qquad \textrm{ in $D^b(\P^2)$.}\]

	We consider each complex $\mathcal K_p^\bullet$ as an object in $D^b(\P^2\times \P^2)$, and consider the derived pushforwards along $p_1$:

\begin{equation}\label{eqn:pushForwardComplex} \R{p_1}_*(\mathcal{K}^\bullet_\bullet) =\left[\R{p_1}_*(\shf K^\bullet_{-2})\to \R{p_1}_*(\shf K^\bullet_{-1})\to \R{p_1}_*(\shf K^\bullet_{0})\right]. \end{equation} Here, we interpret the object that we write $\R{p_1}_*(\mathcal{K}^\bullet_\bullet)$ as living in the derived category of \emph{complexes} of $\OO_{\P^2}$-modules \ie the category of double complexes of $\OO_{\P^2}$-modules, localised at the class of chain maps of double complexes that are quasi-isomorphisms with respect to taking cohomology in the \emph{downwards} direction.  In this sense, it is still a \emph{complex} in the horizontal (rightwards) direction. Mapping $\R{p_1}_*(\mathcal{K}^\bullet_\bullet)$ to its image (induced by totalisation) in $D^b(\Coh{\P^2})$, note that we must still have a quasi-isomorphism $\R{p_1}_*(\operatorname{Tot}(\mathcal{K}^\bullet_\bullet)\to  \shf F^\bullet(-1))$.

We now compute each $\R{p_1}_*\mathcal K_p^\bullet$:

	\begin{lemma}\label{lem:SheafHyperCohom}
		The following equalities hold:
	\begin{align}
\R{p_1}_*\mathcal K_{-2}^\bullet &= \OO_{\P^2}(-2)\otimes \R H^0(\P^2, \shf F^\bullet(-2))\\
\R{p_1}_*\mathcal K_{-1}^\bullet &= \OO_{\P^2}(-1)\otimes \R H^0(\P^2, \Omega\otimes\shf F^\bullet)\\
\R{p_1}_*\mathcal K_{0}^\bullet &= \OO_{\P^2}\otimes \R H^0(\P^2,\otimes\shf F^\bullet(-1))
\end{align}
\end{lemma}
\begin{proof}
	We only prove the first equality to show the idea, the other two are proved similarly.

	We compute
	\[ \mathbb{R}{p_1}_*(\mathcal K_{-2}^\bullet) = \mathbb{R}{p_1}_*\left(\bigwedge^2\left(p_1^*\OO_{\P^2}(-1)\otimes p_2^*\Omega(1)\right)\otimes p_2^*\shf F^\bullet(-1)\right) = \]\[ = \mathbb{R}{p_1}_*\left(p_1^*\OO_{\P^2}(-2)\otimes p_2^*(\bigwedge^2(\Omega(1))\otimes\shf F^\bullet(-1))\right) \] and $\bigwedge^2\Omega(1) \coloneqq \OO_{\P^2}(-1)$, so this object equals 
	\[\mathbb{R}{p_1}_*\left(p_1^*\OO_{\P^2}(-2)\otimes p_2^*\shf F^\bullet(-2)\right) = \OO_{\P^2}(-2)\otimes \mathbb{R}{p_1}_*p_2^*\shf F^\bullet(-2) =\]\[ = \OO_{\P^2}(-2)\otimes H^i(\R H^0(\P^2, \shf F^\bullet(-2)).\]
	(Here we have used both a projection formula and a base change theorem for derived categories, see\eg \cite[Tag 01E8, Tag 08EU]{Stacks}.)
\end{proof}
	
In light of \cref{lem:SheafHyperCohom}, and to save on digital ink, we now introduce notations 
\begin{align*} V_{-2}^\bullet&\coloneqq \R H^0(\P^2, \shf F^\bullet(-2)), \\
	V_{-1}^{\bullet}&\coloneqq \R H^0(\P^2, \Omega\otimes\shf F^\bullet)\\ 
	V_{0}^\bullet &\coloneqq \R H^0(\P^2, \shf F^\bullet(-1))
\end{align*} for these three objects in the derived category of vector spaces.

It follows that we can write 
\begin{equation}\label{eq:newComplex}
	\R{p_1}_*(\mathcal{K}^\bullet_\bullet)(1) = \left[\OO_{\P^2}(-1)\otimes V_{-2}^\bullet\overset{a^\bullet}{\to} \OO_{\P^2}\otimes V_{-1}^\bullet\overset{b^\bullet}{\to} \OO_{\P^2}(1)\otimes V_{0}^\bullet.\right]
\end{equation} and the image of this complex in $D^b(\Coh{\P^2})$ under totalisation must be quasi-isomorphic to $\shf F^\bullet$. We now analyse \eqref{eq:newComplex} carefully.

	First, we need:	
	\begin{proposition}\label{prop:GRR}
		The morphism $\cdot z$ induces a quasi-isomorphism $V_{-2}^\bullet\to V_{0}^\bullet$.
	\end{proposition}
	\begin{proof}
		By \cref{lem:VectorSpaceComplex} it will be enough to show that for any $k$, $\cdot z$ induces an isomorphism \[ H^k(V_{-2}^\bullet)\to H^k(V_{0}^\bullet). \]
		
		By \cref{lem:SheafHyperCohom}, we have \[H^k(V_{-2}^\bullet)\isoto H^k(\R H^0(\P^2, \shf F^\bullet(-2)),\qquad H^k(V_{0}^\bullet)\isoto H^k(\R H^0(\P^2, \shf F^\bullet(-1)).\] 
		To get a handle on the groups $H^k(\R H^0(\P^2, \shf F^\bullet(-2))$, consider the spectral sequence $(E(\shf F^\bullet(-2)), d_r)_{r\ge 0}$ (see \cite[Tag 015J]{Stacks} for the proof of its existence and properties) with second page
		\[ E(\shf F^\bullet(-2))^{p,q}_2 = H^p(\P^2, \sH^q(\shf F^\bullet(-2))) \]
		which converges to $H^*(\R H^0(\P^2, \shf F^\bullet(-2))$, similarly there is a spectral sequence $(E(\shf F^\bullet(-1)), d_r)_{r\ge 0}$ with \[ E(\shf F^\bullet(-1))^{p,q}_2 = H^p(\P^2, \sH^q(\shf F^\bullet(-1))) \] converging to $H^*(\R H^0(\P^2, \shf F^\bullet(-1))$. Then $\cdot z$ induces a morphism of spectral sequences \[m\colon (E(\shf F^\bullet(-2)), d_r)_{r\ge 0}\overset{\cdot z}{\to} (E(\shf F^\bullet(-1)), d_r)_{r\ge 0}.\] However, by \cref{cor:MultByZIsIso}, for any $p$ and $q$ the homomorphism \[H^p(\P^2, \sH^q(\shf F^\bullet(-2)))\overset{\cdot z}{\to}H^p(\P^2, \sH^q(\shf F^\bullet(-1)))\] is an isomorphism. Then $m$ is an isomorphism, so 
		\[ H^k(\R H^0(\P^2, \shf F^\bullet(-2)) \isoto  H^k(\R H^0(\P^2, \shf F^\bullet(-2))\] for all $k$, and so we are done.

	\end{proof}

	 \Cref{prop:GRR}, together with \cref{lem:complexOfVectorSpaces}, imply that there is a complex of vector spaces $V^\bullet$ and quasi-isomorphisms $h\colon V^\bullet\to  V_{-2}^\bullet$ and $g:V_{0}^\bullet\to V^\bullet$. We therefore replace the complex \ref{eq:newComplex} by 
	\begin{equation}\label{eq:newerComplex} 0\to \OO_{\P^2}(-1)\otimes V^\bullet\overset{a^\bullet\circ (1\otimes h)}{\to} \OO_{\P^2}\otimes V_{-1}^\bullet\overset{(1\otimes g)\circ b^\bullet}{\to} \OO_{\P^2}(1)\otimes V^\bullet\to 0 . \end{equation}
	
	\emph{For the rest of this section,} we rename $ a^\bullet\circ (1\otimes h)$ as $a^\bullet$, and $(1\otimes g)\circ b^\bullet$ as $b^\bullet$.
	Note that the total complex of \ref{eq:newerComplex} is still quasi-isomorphic to $ \shf F^\bullet[-1]$.  In the rest of the section, we follow the argument of \cite[Chapter 2]{Nakajimabook} almost \emph{verbatim}, the main difference is that we replace all the vector spaces and linear maps appearing in \emph{loc.cit} by complexes of vector spaces and chain maps. (We note that due to \cref{lem:complexOfVectorSpaces} we can work with the objects $\OO_{\P^2}(i)\otimes V^\bullet_p$ as the tensor products of $\OO_{\P^2}(i)$ with genuine complexes of vector spaces, we will use both viewpoints as convenient.)

	Consider now the morphism $a^\bullet\in \Hom_{\P^2}(\OO_{\P^2}(-1)\otimes V^\bullet, \OO_{\P^2}\otimes V_{-1}^\bullet) = H^0(\P^2, \OO_{\P^2}(1))\otimes \Hom (V^\bullet, V_{-1}^\bullet)$. We can write \[a^\bullet = xa_x^\bullet+ya_y^\bullet +za_z^\bullet,\] with $a_x^\bullet, a_y^\bullet, a_z^\bullet\in \Hom (V^\bullet, V_{-1}^\bullet)$. Similarly, we have $b^\bullet\in H^0(\P^2, \OO_{\P^2}(1))\otimes \Hom(V_{-1}^\bullet,V^\bullet)$, and we write \[b^\bullet = xb_x^\bullet+yb_y^\bullet +zb_z^\bullet,\] with $b_x^\bullet, b_y^\bullet, b_z^\bullet\in \Hom (V_{-1}^\bullet, V^\bullet)$.
	
	The condition that \eqref{eq:newerComplex} is a complex then gives us the following system of equations:
	
	\begin{align*}
		b^\bullet_xa^\bullet_x = 0 &\qquad b^\bullet_ya^\bullet_z + b^\bullet_za^\bullet_y = 0\\
		b^\bullet_ya^\bullet_y = 0 &\qquad b^\bullet_xa^\bullet_z + b^\bullet_za^\bullet_x = 0\\
		b^\bullet_za^\bullet_z = 0 &\qquad b^\bullet_xa^\bullet_y + b^\bullet_ya^\bullet_x = 0
	\end{align*}
	
	Let us now restrict \eqref{eq:newerComplex} to the divisor $L = \{z = 0\}\isoto \P^1$, we obtain 
	
	\begin{equation}\label{eq:newComplexRes} 0\to \OO_{L}(-1)\otimes V^\bullet\overset{a^\bullet|_{L}}{\to} \OO_{L}\otimes V_{-1}^\bullet\overset{b^\bullet|_{L}}{\to} \OO_{L}(1)\otimes V^\bullet\to 0 .\end{equation} 
	with $a^\bullet|_{L} = xa^\bullet_x+ya^\bullet_y,\quad b^\bullet|_{L} = xb^\bullet_x+yb^\bullet_y$. The complex \ref{eq:newComplexRes} must be quasi-isomorphic to $\shf F^\bullet|_{L}$. (Because every term in \eqref{eq:newerComplex} is a (complex of) vector bundles, restriction to $L$ is an exact functor.) But in the same complex, $\coker b^\bullet|_L$ is quasi-isomorphic to $0$ by \cref{lem:complexisFramed}, so there must be a quasi-isomorphism $\ker b^\bullet|_L/\im a^\bullet|_L\isoto \shf F^\bullet|_{L}$.
	Therefore there is a distinguished triangle (in $D^b(\Coh{L})$)
	\[ \OO_{L}(-1)\otimes V^\bullet\overset{a^\bullet|_{L}}{\to} \ker b^\bullet|_{L} \to \shf F^\bullet|_{L}\overset{}{\to}\OO_{L}(-1)\otimes V^\bullet[1] \]
	from which we get a long exact sequence 
	\begin{align*} 0 \to  &H^0(L, \OO_{L}(-1))\otimes V^\bullet\to H^0(L, \ker b^\bullet|_{L})	\to H^0(L, \shf F^\bullet|_{L}) \to  	\\
		&H^1(L, \OO_{L}(-1))\otimes V^\bullet\to H^1(L, \ker b^\bullet|_{L})	\to H^1(L, \shf F^\bullet|_{L}) \to 0 ,\end{align*} from which it follows that $H^i(L, \ker b^\bullet|_{L}) = H^i(L, \shf F^\bullet|_{L}) $ for $i = 0,1$. But since $\shf F^\bullet|_{L} \isoto \OO_{L}\otimes W^\bullet$ for $W^\bullet$ a complex of vector spaces, we have \[H^1(L, \ker b^\bullet|_{L}) = 0,\qquad H^0(L, \ker b^\bullet|_{L}) = H^0(L, \shf F^\bullet|_{L})= W^\bullet.\]
	
	Arguing very similarly, we find another distinguished triangle
	
	\[ \ker b^\bullet|_L\to \OO_L\otimes V_{-1}^\bullet\overset{b^\bullet|_L}{\to} \OO_L(1)\otimes V^\bullet\overset{}{\to} \ker b^\bullet|_L[1]\]
	giving the long exact sequence
	\begin{align*} 0\to H^0(L, \ker b^\bullet|_L)\to H^0(L, \OO_{L})\otimes V_{-1}^\bullet\to &H^0(\OO_{L}(1))\otimes V \to \\
		H^1(L, \ker b^\bullet|_L)\to H^1(L, \OO_{L})\otimes V_{-1}^\bullet\to &H^1(\OO_{L}(1))\otimes V\to 0.
	\end{align*} We know from above that $H^1(L, \ker b^\bullet|_L) = 0$. Using that $H^0(L, \OO_{L}) \isoto \C$ and that we can identify $H^0(\OO_{L}(1))\isoto \C x\oplus \C y$, we get a short exact sequence
	\[ 0\to H^0(L, \ker b^\bullet|_L)\to V_{-1}^\bullet\overset{\tiny \begin{pmatrix}
			b^\bullet_x \\ b^\bullet_y
	\end{pmatrix}}{\to} ( V_{0}^\bullet)^{\oplus 2}\to 0 \] letting us identify $H^0(L, \ker b^\bullet|_L) \isoto \ker b^\bullet_x\cap \ker b^\bullet_y $.

	Let us denote \[ W^\bullet\coloneqq H^0(L, \ker b^\bullet|_L) .\]
	
	Similarly, we can take the dual of \eqref{eq:newComplexRes}, getting
	\[ 0\to \OO_{L}(-1)\otimes (V_{0}^\bullet)\dual\overset{(b^\bullet|_L)\dual}{\to}\OO_{L}\otimes (V_{-1}^\bullet)\dual\overset{(a^\bullet|_L)\dual}{\to} \OO_{L}\otimes (V^\bullet_{-2})\dual\to 0 \]
	which induces a short exact sequence
	\[ 0\to H^0(L, \ker (a^\bullet_L)\dual)\to (V_{-1}^\bullet)\dual \overset{\tiny (a^\bullet_x, a^\bullet_y)}{\to} \left((V_{-2}^\bullet)\dual\right)^{\oplus w}\to 0.\]
	from which it follows that $(a^\bullet_x, a^\bullet_y)\colon (V_{-2}^\bullet)^{\oplus 2}\to V_{-1}^\bullet$ is injective, so in particular $a^\bullet_L$ is an injection on each fibre over a point in $L$. 
	
	In particular, consider the fibres of \cref{eq:newComplexRes} at $(1\!:\!0\!:\!0)$ and $(0\!:\!1\!:\!0)$ respectively, giving 
	\[0\to V_{-2}^\bullet\overset{a^\bullet_x}{\to} V_{-1}^\bullet \overset{b^\bullet_x}{\to}V_{0}^\bullet\to 0\qquad \text{at $(1\!:\!0\!:\!0)$} \]
	and 
	\[0\to V_{-2}^\bullet\overset{a^\bullet_y}{\to} V_{-1}^\bullet \overset{b^\bullet_y}{\to}V_{0}^\bullet\to 0\qquad \text{at $(0\!:\!1\!:\!0)$} \]
	These fibres must be isomorphic to $W^\bullet $, so we also have $W^\bullet \isoto \ker b^\bullet_x/\im a^\bullet_x= \ker b^\bullet_y/\im a^\bullet_y$.
	But now, since $W^\bullet \isoto \ker b^\bullet_x \cap \ker b^\bullet_y$, it follows that \[\im a^\bullet_x \cap \ker b^\bullet_y =\im a^\bullet_y \cap \ker b^\bullet_x = 0\] and therefore $b^\bullet_ya^\bullet_x$ and $b^\bullet_xa^\bullet_y$ are both automorphisms of $V^\bullet$.
	
	Therefore, in the monad \[ (V^\bullet)^{\oplus 2}\overset{\tiny
	(a_x^\bullet, a_y^\bullet)
	}{\to}V_{-1}^\bullet \overset{\tiny
	\begin{pmatrix}
		b_x^\bullet\\
		b_y^\bullet
	\end{pmatrix}
	}{\to} (V^\bullet)^{\oplus 2} \]
	we  
	obtain a splitting $V_{-1}^\bullet \isoto (V^\bullet)^{\oplus 2}\oplus W^\bullet$. Under this splitting, we can write \[ a^\bullet_x = (1_{V^\bullet}, 0, 0),\quad a^\bullet_y = (0, 1_{V^\bullet}, 0), \quad b^\bullet_x = (0, -1_{V^\bullet}, 0), \quad b^\bullet_y = (1_{V^\bullet}, 0, 0).  \]

	Let us go back to \cref{eq:newerComplex}, which we can now rewrite as
	\[ 0\to \OO_{\P^2}(-1)\otimes V^\bullet\overset{a^\bullet}{\to} \OO_{\P^2}\otimes((V^\bullet)^{\oplus 2}\oplus W^\bullet)\overset{b^\bullet}{\to} \OO_{\P^2}(1)\otimes V^\bullet\to 0  .\]
	
	The condition $b^\bullet a^\bullet= 0$ implies in particular that $b^\bullet_z a^\bullet_z = 0$, and it is now straightforward to see that there are  maps \[B_1^\bullet, B_2^\bullet \in \End(V^\bullet),\quad  i^\bullet \in \Hom(W^\bullet, V^\bullet), \quad j^\bullet \in \Hom(V^\bullet, W^\bullet)\] letting us write
	\[ a^\bullet_z = \begin{pmatrix}
		B^1_\bullet \\ B^2_\bullet\\ i^\bullet
	\end{pmatrix}\colon V^\bullet \to (V^\bullet)^{\oplus 2}\oplus W^\bullet, \quad b^\bullet_z = \begin{pmatrix}
	-B^\bullet_2 & B_1^\bullet &j^\bullet
	\end{pmatrix} \colon (V^\bullet)^{\oplus 2}\oplus W^\bullet\to V^\bullet \] such that $[B_1^\bullet, B_2^\bullet] + i^\bullet j^\bullet = 0$.
	
	\begin{proof}[Proof of \cref{prop:PhiExists}]
The mapping  \[ \shf F^\bullet \mapsto M^\bullet_{\shf F^\bullet} \coloneqq (V^\bullet, W^\bullet, B_1^\bullet, B_2^\bullet, i^\bullet, j^\bullet). \] 
defines an object of $D^b(\Pimod)$ determined by $\shf F^\bullet$.
	
	Every construction used above is functorial, so the assignment $\shf F^\bullet \mapsto M^\bullet_{\shf F^\bullet} $ induces a functor $\phi \colon D^b(\CohlPTwo)\to D^b(\Pimod)$.
\end{proof}
	
	To show that $\phi$ is a \emph{triangulated} functor between the derived categories, we need an additional small argument:
	\begin{lemma}
		The functor $\phi$ is triangulated\ie it takes distinguished triangles to distinguished triangles.
	\end{lemma}
	\begin{proof}
		
		Let $\shf K^\bullet\to \shf F^\bullet\to \shf G^\bullet\overset{}{\to}\shf K^\bullet[1]$ be a distinguished triangle of objects in $D^b(\CohlPTwo)$. The functor $\phi$ certainly induces morphisms 
		\begin{equation}\label{eqn:toDistTri}  M^\bullet_{\shf K^\bullet} \to M^\bullet_{\shf F^\bullet}\to M^\bullet_{\shf G^\bullet}\to M^\bullet_{\shf K^\bullet}[1],\end{equation} we must show that this is a distinguished triangle.
		We write
		\[ (M^\bullet_{\shf F^\bullet}) = \left((M^\bullet_{\shf F^\bullet})_\infty, (M^\bullet_{\shf F^\bullet})_0, i^\bullet_{\shf F^\bullet}, j^\bullet_{\shf F^\bullet}, {B_1}^\bullet_{\shf F^\bullet},{B_2}^\bullet_{\shf F^\bullet}\right) \] and similarly for $M^\bullet_{\shf K^\bullet}$ and $M^\bullet_{\shf G^\bullet}$.
		In order to show that \eqref{eqn:toDistTri} is distinguished in $D^b(\Pimod)$, it will be enough to show that the induced triangles in the derived category of vector spaces
		\[(M^\bullet_{\shf K^\bullet})_0\to (M^\bullet_{\shf F^\bullet})_0\to(M^\bullet_{\shf G^\bullet})_0\to (M^\bullet_{\shf K^\bullet})_0[1]\quad \textrm{and}\]\[(M^\bullet_{\shf K^\bullet})_\infty\to (M^\bullet_{\shf F^\bullet})_\infty\to (M^\bullet_{\shf G^\bullet})_\infty\to (M^\bullet_{\shf K^\bullet})_\infty[1],\] are distinguished. We only show it for the first of these, the second can be shown \emph{mutatis mutandis}. By construction, we have
		\[ \left(M^\bullet_{\shf K^\bullet}\right)_0 = \R H^0(\P^2, \shf K^\bullet(-1)),\quad \left(M^\bullet_{\shf F^\bullet}\right)_0 = \R H^0(\P^2, \shf F^\bullet(-1)),\] \[\textrm{and }\left(M^\bullet_{\shf G^\bullet}\right)_0 = \R H^0(\P^2, \shf G^\bullet(-1)).\]

But because \[ \shf K^\bullet(-1)\to \shf F^\bullet(-1)\to \shf G^\bullet(-1)\to \shf K^\bullet(-1)[1] \] is distinguished, the triangle \[ (M^\bullet_{\shf K^\bullet})_0\to (M^\bullet_{\shf F^\bullet})_0\to(M^\bullet_{\shf G^\bullet})_0\to (M^\bullet_{\shf K^\bullet})_0[1] \] is precisely the distinguished triangle \[ \R H^0(\P^2, \shf K^\bullet(-1))\to \R H^0(\P^2, \shf F^\bullet(-1))\to \R H^0(\P^2, \shf G^\bullet(-1))\overset{}{\to}\R H^0(\P^2, \shf K^\bullet(-1))[1] .\]
	\end{proof}

	\subsection{Showing that the functors are equivalences}
	We can now prove \cref{thm:mainIntro}:
	\begin{theorem}[= \cref{thm:mainIntro}]\label{thm:main}
		The functors $\phi, \psi$ are  mutually inverse equivalences of triangulated categories.
	\end{theorem}
	\begin{proof}
		We start by showing that $\psi\circ\phi = \id_{D^b(\CohlPTwo)}$.
		Let $\shf F^\bullet \in D^b(\CohlPTwo)$: the functor $\phi$ maps $\shf F^\bullet$ to
		\[ \phi(\shf F^\bullet) = (V^\bullet, W^\bullet, B_1^\bullet, B_2^\bullet, i^\bullet, j^\bullet) \] such that, by construction of $\phi$, the element
		\[ \psi(\phi(\shf F^\bullet)) = \left[0\to \OO_{\P^2}(-1)\otimes V^\bullet\overset{a^\bullet}{\to} \OO_{\P^2}\otimes ({V^\bullet}^{\oplus 2}\oplus W^\bullet)\overset{b^\bullet}{\to} \OO_{\P^2}(1)\otimes V^\bullet\to 0\right] \] is quasi-isomorphic to $\shf F^\bullet$.

The other direction is trickier. Since we know that $\psi\circ\phi = \id_{D^b(\CohlPTwo)}$, it is enough to show that $\psi$ is injective on objects.

So consider two objects $M^\bullet, N^\bullet\in D^b(\Pimod)$, such that $\psi(M^\bullet) = \psi(N^\bullet)$. We must show that $M^\bullet\isoto N^\bullet$.

We can assume without loss of generality that both $M^\bullet$ and $N^\bullet$ lie in $D^{[0,n]}(\Pimod)$.

To show that $M^\bullet$ is quasi-isomorphic to $N^\bullet$, we induct on $n$. We first consider the base case $n = 0$. Then we can take $ M, N \in \Pimod$, and suppose we know that there is a quasi-isomorphism \[ f\colon \psi'(M)\to \psi'(N). \] We write out $f$ as a quasi-isomorphism of complexes of sheaves
\begin{equation}\label{eqn:InductionBase} \begin{tikzcd}
	\psi'(M)  \arrow[d, "f"] & \OO_{\P^2}(-1)\otimes M_0 \arrow[r, "a_M"] \arrow[d, "f_{-2}"] & \OO_{\P^2}\otimes (M_0^{\oplus 2}\oplus M_\infty) \arrow[r, "b_M"] \arrow[d, "f_{-1}"] & \OO_{\P^2}(1)\otimes M_0 \arrow[d, "f_0"]  \\
	\psi'(N)       & \OO_{\P^2}(-1)\otimes N_0 \arrow[r, "a_N"]                            & \OO_{\P^2}\otimes (N_0^{\oplus 2}\oplus N_\infty) \arrow[r, "b_N"]                         & \OO_{\P^2}(1)\otimes N_0                
\end{tikzcd} .\end{equation}

Taking the restriction of $f$ to $L$ gives a quasi-isomorphism

\[ \begin{tikzcd}
	\psi'(M)|_L  \arrow[d, "f|_L"] & \OO_{L}(-1)\otimes M_0 \arrow[r, "a_M"] \arrow[d, "f_{-2}|_L"] & \OO_{L}\otimes (M_0^{\oplus 2}\oplus M_\infty) \arrow[r, "b_M"] \arrow[d, "f_{-1}|_L"] & \OO_{L}(1)\otimes M_0 \arrow[d, "f_0|_L"]  \\
	\psi'(N)|_L       & \OO_{L}(-1)\otimes N_0 \arrow[r, "a_N"]                            & \OO_{L}\otimes (N_0^{\oplus 2}\oplus N_\infty) \arrow[r, "b_N"]                         & \OO_{L}(1)\otimes N_0                
\end{tikzcd} \] where the only non-zero cohomology objects are along the middle column (using \cref{lem:complexisFramed}), giving an \emph{isomorphism} $\OO_{L}\otimes M_\infty\to \OO_{L}\otimes N_\infty$, which corresponds to an isomorphism $f_\infty\colon M_\infty\to N_\infty$. 

We must now show that $f$ induces an isomorphism $M_0\to N_0$. To start, let 
\[ 0\to M^\infty \to M\to M^q\to0, \qquad 0\to N^\infty\to N\to N^q\to 0  \] be the short exact sequences determined by the torsion theory in $\Pimod$ (see \cref{prop:torsTheoryModules}.) In particular, $M^\infty, N^\infty$ lie in $\Pimodinf$, and $M^q, N^q$ lie in $\Pimodtor$.   Then consider the fact that $\psi'$ is an \emph{exact} functor by \cref{lem:PsiIsExact}, so in particular 
\[ 0\to \psi'(M^\infty) \to \psi'(M)\to \psi'(M^q)\to0\textrm{ and }  0\to \psi'(N^\infty) \to \psi'(N)\to \psi'(N^q)\to0\] are exact. By \cref{prop:TorsThyFunctorial}, this gives us a commutative diagram
\[\begin{tikzcd}
	0 \arrow[r] & \psi'(M^\infty) \arrow[r] \arrow[d] & \psi'(M) \arrow[r] \arrow[d] & \psi'(M^q) \arrow[r] \arrow[d] & 0 \\
	0 \arrow[r] & \psi'(N^\infty) \arrow[r]           & \psi'(N) \arrow[r]           & \psi'(N^q) \arrow[r]           & 0
\end{tikzcd}\] where the vertical arrows are isomorphisms. These arrows induce  isomorphisms $ H^0(\P^2,\psi'(M^q))\isoto  H^0(\P^2,\psi'(M^q) )$ and $H^1(\P^2,\psi'(M^\infty)(-1))\isoto H^1(\P^2,\psi'(N^\infty)(-1))$. \Cref{prop:basicTorfree} and \cref{prop:basicTorsion} now imply that we have \[M_0 = H^0(\P^2,\psi'(M^q))\oplus H^1(\P^2,\psi'(M^\infty)(-1))\isoto\]\[\isoto H^0(\P^2,\psi'(N^q))\oplus H^1(\P^2,\psi'(N^\infty)(-1))= N_0.\] So $f$ induces isomorphisms $f_\infty\colon M_\infty\isoto N_\infty$ and $f_0\colon M_0\isoto N_0$, and commutativity of the diagram \eqref{eqn:InductionBase} shows (tracing through the definitions of $a_M$ and $b_M$) that the linear maps that form part of the data of $M$ and $N$ also intertwine with $f_\infty, f_0$ in the desired way. Therefore $f$ induces an isomorphism $M\isoto N$. This concludes the base case.

 So suppose that there is a $k$ for which we have shown that for any $M'^\bullet, N'^\bullet\in D^{[0,k]}(\Pimod)$,  $M'^\bullet$ is quasi-isomorphic to $N'^\bullet$ if there is a quasi-isomorphism $\psi(M'^\bullet) \to \psi(N'^\bullet)$. 

Now let $M^\bullet$ and $N^\bullet$ lie in $D^{[0,k+1]}(\Pimod)$, and suppose that $\psi(M^\bullet)\isoto \psi(N^\bullet)$. There are distinguished triangles
\[ \tau_{\le k}M^\bullet\to M^\bullet\to H^k(M^\bullet)[-k]\overset{\delta_M}{\to}\tau_{\le k}M^\bullet[1] \textrm{ and}\] 
\[ \tau_{\le k}N^\bullet\to N^\bullet\to H^k(N^\bullet)[-k]\overset{\delta_N}{\to}\tau_{\le k}N^\bullet[1] .\]Then we have, since $\psi$ is a triangulated functor, a distinguished triangle
\[ \psi(\tau_{\le k}M^\bullet)\to \psi(M^\bullet)\to \psi(H^k(M^\bullet[-k]))\overset{\psi(\delta_M)}{\to} \psi(\tau_{\le k}M^\bullet)[1] .\]
But it follows that $ \phi(\psi(M^\bullet))$ is quasi-isomorphic to $ \phi(\Cone(\psi(\delta_M[-1]))$, which is quasi-isomorphic to the cone of \[ \phi\psi(\delta_M[-1])\colon \phi\psi(H^k(M^\bullet[-k-1]))\to \phi\psi(\tau_{\le k}M^\bullet) .\] By the induction hypothesis and the base case, there are quasi-isomorphisms $H^k(M^\bullet[-k-1])\isoto\phi\psi(H^k(M^\bullet[-k-1]))\isoto H^k(N^\bullet[-k-1])$, and $\tau_{\le k}M^\bullet\isoto\phi\psi(\tau_{\le k}M^\bullet) \isoto\tau_{\le k}N^\bullet $.
But then we have quasi-isomorphisms
\[ M^\bullet \isoto \Cone(\delta_M[-1])\isoto\Cone(\phi\psi(\delta_M[-1]))\isoto \]\[\isoto \Cone(\phi\psi(\delta_N[-1]))\isoto \Cone(\delta_N[-1])\isoto N^\bullet. \]
	\end{proof}
	
	It remains to be shown that the functors $\phi, \psi$\todo{check functor names again} indeed generalise the constructions given in \cref{sec:basics}:
	
	\begin{corollary}\label{lem:sendsTorsionWhereItShouldGo}
		\begin{enumerate}

		\item Let $M\in \Pimod$. Then $\psi(M)$ is quasi-isomorphic to the complex $C^\bullet_M$. 
		If $M\in \Pimodinf$, then $\psi(M)\in \CohlPTwo^{tf}[1]$, and $C^\bullet_M$ is quasi-isomorphic to the complex $E_1(\phi(\psi(M)))$.
		On the other hand, if $M\in \Pimodtor$, then $\psi(M)\in \CohlPTwo^{T}$, and $C^\bullet_M$ is quasi-isomorphic to the complex $E_0(\phi(\psi(M)))$.
		
		\item Let $\shf F\in \CohlPTwo$. Then $H^0(\phi(\shf F))\in \Pimodtor$, and $H^1(\phi(\shf F))\in \Pimodinf[1]$.
		\end{enumerate}
	\end{corollary}
	\begin{proof}
		Point 1) has three claims to be shown. The first follows immediately from the construction of the functor $\psi$. The second and third follow from \cref{lem:complexisFramed} and \cref{thm:main}.
		
		As for point 2, this follows from the construction of the functor $\phi$ and \cref{lem:complexisFramed}: The big double complex $\mathcal K^{\bullet, \bullet}$ from \cref{sec:buildingPhi} is quasi-isomorphic to $\shf F(-1)$, so the only nonzero cohomology object of $H^0_\downarrow(\mathcal K^{\bullet, \bullet}(1))$ must be at the end (and it must be the torsion subsheaf $T_{\shf F}$ of $\shf F$). For the same reason, the only nonzero cohomology object of $H^1_\downarrow(\mathcal K^{\bullet, \bullet})$ must be at the end, (and it must be the quotient $\shf F/T_{\shf F}$).
	\end{proof}

\section{Tilting and the derived equivalence}\label{sec:tilting}

We are almost ready to prove \cref{thm:mainIntro2}:
\begin{proposition}\label{thm:TiltEquivalence}
The functors $\psi$ and $\phi$ described in \cref{thm:main} induce an equivalence of $\CohlPTwo$ with the backward tilt $\backtilt{\Pimod, \mathfrak S}$ of $\Pimod$, and an equivalence of $\Pimod$ with the forward tilt $\tilt{\CohlPTwo, \mathfrak{T}}$.
\end{proposition} \begin{proof}
This is now fairly easy: Let $\shf F \in \CohlPTwo\subset D^b(\CohlPTwo)$, and consider the short exact sequence \[ 0\to  T_{\shf F}\to \shf F\to \shf F/ T_{\shf F}\to 0 \] given by the torsion theory on $\CohlPTwo$, \cref{prop:TorsionTheoryInCoh}. Applying $\phi$ to this sequence, we obtain a distinguished triangle
\[ \phi( T_{\shf F})\to \phi(\shf F)\to \phi(\shf F/ T_{\shf F})\to \phi(\shf T_{\shf F})[1] .\]

However, by \cref{lem:sendsTorsionWhereItShouldGo}, $\phi(T_{\shf F})\in \Pimodtor$, and $ \phi( T_{\shf F})\in \Pimodinf$. But this shows that $\phi(\shf F)\in \tilt{\Pimod, \mathfrak{S}}$.

In the other direction, let $M^\bullet\in \tilt{\Pimod, \mathfrak{S}}$. Then $H^0(M^\bullet)\in \Pimodtor, \quad H^1(M^\bullet)\in \Pimodinf$, and so, by \cref{lem:sendsTorsionWhereItShouldGo}, $\psi(M^\bullet)\in \CohlPTwo$.

To prove the second equivalence, we can use the same argument with $\psi$ in place of $\phi$ and $\Pimod$ interchanged with $\CohlPTwo$, shifting by $[1]$ as appropriate.
\end{proof}

\begin{proof}[Proof of \cref{thm:mainIntro2}]
	This now follows from \cref{thm:TiltEquivalence} and \cref{lem:sendsTorsionWhereItShouldGo}.
\end{proof}

	Given a torsion theory $(\cat T, \cat F)$ of an abelian category $\cat A$, the torsion class $\cat T$ is \emph{tilting}  \cite[Section I.3]{HappelReitenSmalø} if, for every $a\in A$ there is an object $t\in \cat T$ such that there is a monomorphism $a\injto t$, dually $\cat F$ is \emph{cotilting} if for every $a\in A$ there is an object $f\in F$ such that there is an epimorphism $f\onto a$.
	\begin{proposition}\label{prop:InfGenisTilting}
		The subcategory $\Pimodinf$ is tilting in the category $\Pimod$.
	\end{proposition}
	
	\begin{proof}
		Let $M\in \Pimod$. We know that, since $\mathfrak S = (\Pimodinf, \Pimodtor)$ is a torsion theory of $\Pimod$, there is a short exact sequence
		\[ 0\to M^\infty\to M\overset{q}{\to} Q\to 0 \] with $M^\infty\in \Pimodinf$, $Q\in \Pimodtor$.
		Let $p_1, \dots, p_k$ be a set of generators of $Q$, and choose lifts $m_1, \dots, m_k\in M$ (i.e., $q(m_i) = p_i$ for every $i$). 
		We write $M = (M_\infty, M_0, i,j, B_1, B_2)$. Then every $m_i\in M_0$, and it follows that $\operatorname{Span}(i(M_\infty), m_1, \dots, m_k) = M_0$. We choose a linear map $f\colon\C^k\to M_0$ such that $\im(f) = \operatorname{Span}(m_1, \dots, m_k)$.
		
		Let us then define a new $\Pi$-module $M'$ as 
		\[ M' = (M_\infty\oplus \C^k, M_0, (i+f), (j,0), B_1, B_2) .\]
		
		Then, by construction, $M'\in \Pimodinf$, and there is an obvious monomorphism $M\injto M'$.
	\end{proof}
	The following simple corollary might be of interest:
	\begin{corollary}
		The category $\CohlPTwo^{tf}$ is cotilting in $\CohlPTwo$. In particular, for any $\shf F\in \CohlPTwo$, there are a $\shf G\in \CohlPTwo^{tf}$ and a surjective sheaf homomorphism $\shf G\onto \shf F$.
	\end{corollary}
	\begin{proof}
		This follows from \cref{prop:InfGenisTilting} and \cite[Proposition 3.11]{StovicekKernerTrlifaj}.
	\end{proof}

	While we have used tilting with torsion theories (i.e., \emph{HRS}-tilting, from \cite{HappelReitenSmalø}) in this paper, the more usual version of tilting involves a \emph{tilting object}. This notion was originally defined for objects in module categories by Happel and Ringel \cite{HappelRingel82}, following Brenner and Butler's definition for quivers with relations \cite{BrennerButler80}. Happel, Reiten, and Smalø also give a generalised definition of a torsion object, valid for any abelian category $A$  for which there exists a commutative Artinian ring $R$ such that all $\Hom_A(X, Y)$-spaces are finite-length $R$-modules, later extended by Colpi and Fuller \cite{ColpiFuller} to arbitrary abelian categories. We now summarise the definition of Happel, Reiten, and Smalø:
	
	So let $\cat A$ be an abelian category, let $X\in \cat A$ be an object, and set $R= \End_{\cat A}(X)^{op}$, the opposite endomorphism algebra.
	\begin{definition}{\cite[21]{HappelReitenSmalø}}
		$X$ is a \emph{tilting object} of $X$ if the following conditions are satisfied:
		\begin{itemize}
			\item There exists a torsion theory $(\cat T, \cat F)$ of $\cat A$ for which $\cat T$ is tilting,
			\item There is an identity $\cat T = \cat{Fac} X$, where $\cat{Fac} X$ is the full subcategory of $\cat A$ of all quotients of finite direct sums of copies of $X$.
			\item For all $Y\in \cat T$ and all $i>0$, $\Ext^i(X, Y) = 0$.
			\item If $Z\in \cat T$ satisfies $\Ext^i(Z, Y) = 0$ for all $Y\in T$ and all $i>0$, then $Z$ is a finite direct sum of copies of $X$.
			\item If $\Ext^i(X, Y) = 0$ for all $i$ and any $Y\in \cat A$, then $Y = 0$.
		\end{itemize}
	\end{definition}
	
	Given such a tilting object $X$, one says that $(\cat T, \cat F)$ is given by $X$. (One can dually define a \emph{cotilting object}, but we do not write it out here.) Finally, given a tilting object $X$, there is an equivalence of abelian categories $\backtilt{\cat A, (\cat T, \cat F)}\isoto R\cat{-mod}$ and a derived equivalence $D^b(A)\isoto D^b(R\cat{-mod})$ \cite[Theorem 4.6]{HappelReitenSmalø}.

	Since we have shown in \cref{thm:TiltEquivalence} that $\Pimod$ is equivalent to the forward tilt of $\CohlPTwo$ with respect to $(\CohlPTwo^{T}, \CohlPTwo^{tf})$, one may wonder if there is a tilting object in $\CohlPTwo$ inducing this equivalence. But this is false:

\begin{proposition}
	There is no tilting object $\shf F\in\CohlPTwo$ such that $\Pimod\isoto \End_{\CohlPTwo}(\shf F)$. 

	\end{proposition}
	\begin{proof}

		Suppose for a contradiction that there is such a tilting object $\shf F$, then $\Pi = \End_{\CohlPTwo}(\shf F)$, and by \cite[Theorem 4.6]{HappelReitenSmalø}, the Grothendieck group $K_0(\Pimod)$ of finite-dimensional $\Pi$-modules would be free abelian of finite rank. But there are infinitely many simple $\Pi$-modules; for instance, any closed subscheme  $Z\subset (\P^2\setminus L)$ corresponds to a torsion sheaf $\OO_Z\in \CohlPTwo^T$, and therefore to a $\Pi$-module of dimension $(0, \dim_\C \OO_Z)$. In particular, there is a unique simple $(0,1)$-dimensional $\Pi$-module for any point in $\A^2$, so $K_0(\Pi\cat{-mod})$ cannot be finitely generated.

\end{proof}

\section{Perverse sheaves on $\P^2$}\label{sec:pervy}

In the paper \cite{HenniMarcosVidalMartins} (see also \cite{JardimVidalMartins}), the authors construct a category of \emph{perverse sheaves} on any projective scheme $\mathbb Y\subset \P^n \coloneqq \Proj \C[x_0, \dots, x_n]$ containing the line $\ell = \{x_0 = x_3 =\cdots =x_{n-2} = 0\}$. In particular, they say that an object $\shf F^\bullet\in D^b(\mathbb Y)$ is a \emph{perverse sheaf} if the following conditions hold:
\begin{itemize}
	\item $\sH^i(\shf F^\bullet) = 0$ for $i\ne 0,1$,
	\item $\sH^0(\shf F^\bullet)$ is a torsion-free sheaf,
	\item $\sH^1(\shf F^\bullet)$ is a torsion sheaf supported away from $\ell$.
\end{itemize}
They additionally define a \emph{perverse instanton sheaf} to be any object  $\shf G^\bullet\in D^b(\mathbb{Y})$ that is quasi-isomorphic to a complex of the type
\[ \OO_{\mathbb{Y}}(-1)^{\oplus c}\to \OO_{\mathbb Y}^{\oplus a}\to \OO_{\mathbb{Y}}(1)^{\oplus c} \] and for which $\mathbb L f^*
\shf G^\bullet$ is a sheaf object, where $f\colon \ell \to \mathbb Y$ is the inclusion. Furthermore, they say that a perverse instanton sheaf $\shf G^\bullet$ is \emph{of splitting type} if $\mathbb Lf^*\shf G^\bullet$ is free. 

They then construct an abelian category $\mathfrak{A}(\mathbb Y)$ called the \emph{ADHM category over $\mathbb Y$} (see \cite[Section 5.5]{HenniMarcosVidalMartins}), and prove the following theorem:

\begin{theorem}[{\cite[Theorem 5.9]{HenniMarcosVidalMartins}}]\label{thm:HMVM}
	Let $\cat{PI}(\mathbb Y)$ be the category of perverse instanton sheaves of trivial splitting type on $\mathbb Y$. Then there is a functor $\mathbb F\colon \mathfrak{A}(\mathbb Y)\to \mathsf{PI}(\mathbb Y)$, such that:
	\item If $\Pic(\mathbb Y) = \Z$, then $\mathbb F$ is essentially surjective,
	\item If $\mathbb Y$ is either $\P^2$ or an arithmetically Cohen-Macaulay variety of dimension at least 3, then $\mathbb F$ is faithful.
\end{theorem}

In \emph{ibid.} it is also shown that for $\mathbb Y = \P^2$, the category $\mathfrak A(\P^2)$ is identical to the category $\Pimod$ that we defined in \cref{sec:ADHMModules}, and that in this case, every perverse instanton sheaf is a perverse sheaf.

In this specific case, we can use \cref{thm:TiltEquivalence} to strengthen \cref{thm:HMVM}:
\begin{theorem}\label{thm:ImproveJardim}
	Set $\mathbb Y = \P^2$. Then the functor $\mathbb F$ is an equivalence of categories.
\end{theorem}

\begin{proof}
	We check that the functor $\mathbb F\colon \mathfrak{A}(\P^2)\to \mathsf{PI}(\mathbb P^2)$ is constructed (\cite[Lemma 5.8]{HenniMarcosVidalMartins}) by mapping an object $M = (V, W, i, j, B_1, B_2)\in \Pimod\isoto \mathfrak{A}(\P^2)$ to the complex 
	\[ C_M^\bullet =\left[\OO_{\P^2}(-1)\otimes V \to \OO_{\P^2}\otimes (V^{\oplus 2}\oplus W)\to \OO_{\P^2}(1)\right] \] that we constructed in \cref{eq:simpleModuleComplex}. But this functor is the restriction of the functor $\psi$ from \cref{thm:main} to the heart of the standard $t$-structure on $\Pimod$.

	Therefore, the functor $\mathbb F$ induces an isomorphism between the category $\cat{PI}(\mathbb Y)$ and the forward tilt $\tilt{\CohlPTwo, \mathfrak{T}}$ of the category $\CohlPTwo$. But the functor $\mathbb{F}$ is by \cref{thm:TiltEquivalence} an equivalence of $\tilt{\CohlPTwo, \mathfrak T}$ with $\Pimod\isoto \mathfrak A(\P^2)$, so $\mathbb F$ is an equivalence.
\end{proof}

\printbibliography
\end{document}